\documentclass[reqno,12pt]{amsart}
\usepackage{amsmath,amsthm,amssymb,mathtools,geometry,xcolor,enumerate,hyperref,esint}
\IfFileExists{bbold.sty}{\usepackage{bbold}}{}

\usepackage{verbatim}

\newtheorem{thm}{Theorem}
\newtheorem{prop}[thm]{Proposition}
\newtheorem{lem}[thm]{Lemma}
\newtheorem{cor}[thm]{Corollary}

\newtheorem{ex}[thm]{Example}

\theoremstyle{definition}
\newtheorem{defn}[thm]{Definition}
\newtheorem{rem}[thm]{Remark}

\newtheorem*{transverseconjecture}{Conjecture}

\renewcommand{\d}{\partial}
\newcommand{\dbar}{\overline{\partial}}
\newcommand{\ddbar}{\sqrt{-1}\d\overline{\d}}
\newcommand{\db}{\d_b}
\newcommand{\dbarb}{\dbar_b}
\newcommand{\ddbarb}{\sqrt{-1}\db\dbarb}

\newcommand{\nddbarb}{\frac{\sqrt{-1}}{2\pi}\db\dbarb}

\renewcommand{\[}{\begin{equation}}
	\renewcommand{\]}{\end{equation}}

\newcommand{\al}{\alpha}
\newcommand{\be}{\beta}
\newcommand{\ga}{\gamma}
\newcommand{\la}{\lambda}
\newcommand{\ka}{\kappa}

\newcommand{\vp}{\varphi}

\newcommand{\RR}{\mathbb{R}}
\newcommand{\CC}{\mathbb{C}}

\newcommand{\PP}{\mathbb{P}}

\newcommand{\sD}{\mathcal{D}}

\newcommand{\sW}{\mathcal{W}}
\newcommand{\sG}{\mathcal{G}}
\newcommand{\sL}{\mathcal{L}}

\newcommand{\sO}{\mathcal{O}}

\newcommand{\sF}{\mathcal{F}}

\newcommand{\ii}{\sqrt{-1}}
\newcommand{\Div}{\operatorname{Div}}

\numberwithin{equation}{section}
\counterwithin{thm}{section}

\counterwithin*{case}{thm}

\hypersetup{
	colorlinks=true,
	linkcolor=blue,
	citecolor=red,
	urlcolor=magenta
}
\allowdisplaybreaks
\author{P. Sivaram}
\address{P. Sivaram \\  Institut for Matematik, Aarhus University, Ny Munkegade 118, 8000, Aarhus C, Denmark. }
\email{sivaram@math.au.dk}

\begin{document}

\title[Generalized Monge--Amp\`ere equations on Sasaki manifolds]
{Intersection numbers and generalized Monge--Amp\`ere equations
on Sasaki manifolds}

\begin{abstract}
We give a numerical characterization of solvability for the generalized
Monge--Amp\`ere equation of Datar--Pingali on compact Sasaki
manifolds. A basic K\"ahler class contains a
smooth positive solution if and only if certain explicit intersection
inequalities hold on every proper irreducible foliated subvariety of
positive transverse dimension. The proof combines mass concentration
along foliated divisors with a characterization of solvability by the
cone condition, which we establish for compact homologically orientable
transversely K\"ahler foliations with oriented leaves. The numerical
criterion applies also to irregular Reeb flows.
\end{abstract}
\maketitle

\section{Introduction}

The transverse Calabi--Yau theorem gives a starting point for the
study of complex Monge--Amp\`ere equations on a Sasaki manifold. Let
$(S^{2n+1},\xi,\eta,\Phi,g)$ be compact and connected, and fix its
Reeb foliation and transverse complex structure. If $\omega_0$ is a
transverse K\"ahler form and $F$ is a smooth basic function satisfying
$\int_S e^F\omega_0^n\wedge\eta=\int_S\omega_0^n\wedge\eta$, then
there is a smooth basic potential $\vp$, unique up to a constant,
such that
$$
 (\omega_0+\ddbarb\vp)^n=e^F\omega_0^n,\qquad
 \omega_0+\ddbarb\vp>0 .
$$
Here a basic function is constant along the Reeb orbits, and its
complex Hessian is computed on local K\"ahler transversals. El
Kacimi-Alaoui proved the theorem for compact homologically orientable
transversely K\"ahler foliations~\cite[Section~3.5]{EK}. Other
equations studied in this setting include the Sasaki--Ricci flow of
Smoczyk, Wang and Zhang~\cite{SWZ}, and the transverse second order geometric
flow studied by Bedulli, He and Vezzoni~\cite{BHV}.

Feng and Zheng proved smooth solvability under a cone condition, for transverse Hessian quotient equations on compact oriented taut foliations of arbitrary
leaf dimension~\cite[Section~7]{FZ}. For uniform $L^\infty$
estimates for transverse Hessian equations relative to the
corresponding envelopes, see~\cite{SivaramHessian}.

The transverse $J$-equation already illustrates what changes when a
second transverse K\"ahler form $\chi$ enters the equation. One seeks
a form $\Omega\in[\omega_0]_B$ for which
$$
 \operatorname{tr}_{\Omega}\chi=\frac{n\chi\wedge\Omega^{n-1}\wedge\eta}
           {\Omega^n\wedge\eta}=c_J,\qquad
 c_J=\frac{n\int_S\chi\wedge\omega_0^{n-1}\wedge\eta}
           {\int_S\omega_0^n\wedge\eta}.
$$
The classes determine $c_J$, but existence imposes a further
positivity condition on the pair $([\chi],[\omega_0])$. In the Sasaki class
$[\omega_0]_B=[\tfrac12d\eta]_B$, Vezzoni and Zedda introduced
the Sasaki $J$-flow, proved long-time existence for every initial
potential, and obtained convergence when $\chi$ has nonnegative
transverse holomorphic bisectional curvature~\cite[Theorem~1.1]{VZ}.
Zedda subsequently proved $C^\infty$-convergence under the
positivity assumption $c_J\,\tfrac12d\eta-(n-1)\chi>0$ and gave
an application to the lower boundedness of the Sasaki Mabuchi
energy~\cite[Theorems~1.1 and~5.2]{Zedda}.

On a compact K\"ahler manifold $X$ of dimension $n\geq2$, the precise
positivity condition for the $J$-equation is known. Write
$c_J=n\int_X\chi\wedge\omega_0^{n-1}/\int_X\omega_0^n$.
Song and Weinkove proved that the $J$-flow converges smoothly to a
solution, from any initial metric in $[\omega_0]$, if and only if
the class contains a K\"ahler form $\widehat\Omega$ satisfying
$$
 c_J\widehat\Omega^{n-1}
       -(n-1)\chi\wedge\widehat\Omega^{n-2}>0
$$
\cite[Theorem~1.1]{SW}. This cone condition requires finding a
particular representative. Lejmi and Sz\'ekelyhidi asked whether
one could instead test the two classes on subvarieties~\cite{LS}.
Their proposed condition is
$$
 \int_{Z_{\rm reg}}\bigl(c_J\omega_0^m-
                m\chi\wedge\omega_0^{m-1}\bigr)>0
$$
for every irreducible analytic subvariety $Z\subset X$ of dimension
$1\leq m<n$. Gao Chen proved the criterion under a uniform version
of these inequalities~\cite{Chen}. Datar and Pingali proved the
strict numerical criterion on projective manifolds as part of their
theorem for generalized Monge--Amp\`ere equations~\cite[Theorem~1.1]{DP}.
Jian Song established the strict criterion for the $J$-equation on
arbitrary compact K\"ahler manifolds~\cite[Corollaries~1.1
and~1.2]{Song}.For further results on the $J$-equation and the $J$-flow on
K\"ahler surfaces, see~\cite{XXChen2000,Weinkove04,SWdeg,FLSW},
for the toric case see~\cite{CSToric}, and for the extension to
inverse $\sigma_k$-flows see~\cite{FLM}.

In our numerical characterization of the transverse K\"ahler cone
of a compact Sasaki manifold~\cite{Sasaki}, we tested basic
$(1,1)$-classes on closed foliated analytic subsets. Such a subset
is locally the inverse image of an analytic set on a transversal.
In the regular case, integration along the Reeb circles recovers the
intersection numbers on the K\"ahler quotient, up to their common
period. The same integrals on $S$ also make sense for an irregular
Reeb flow. This suggests asking whether mixed intersections on
foliated analytic subsets characterize the solvability of a transverse
generalized Monge--Amp\`ere equation. We formulate the question for
foliations of arbitrary positive leaf dimension.

Let $(M,\mathcal F)$ be a compact connected, homologically orientable
transversely K\"ahler manifold of transverse complex dimension $n$.
Assume its leaves are oriented of real dimension $d$. Choose a taut
bundle-like metric with characteristic $d$-form $\tau$~\cite{Masa}.
For transverse K\"ahler forms $\omega_0,\chi$, nonnegative constants
$c_1,\ldots,c_{n-1}$, and a smooth real basic function $f$, consider
\begin{equation}\label{eq:main}
 \Omega^n=\sum_{k=1}^{n-1}c_k\chi^{n-k}\wedge\Omega^k+f\chi^n,
 \qquad \Omega=\omega_0+\ddbarb\vp>0 .
\end{equation}
By basic Stokes, a necessary condition is
\begin{equation}\label{eq:normal}
 \int_M\left(\omega_0^n-\sum_{k=1}^{n-1}
        c_k\chi^{n-k}\wedge\omega_0^k\right)\wedge\tau
   =\int_M f\chi^n\wedge\tau .
\end{equation}
We assume \eqref{eq:normal} throughout. We require $f>0$ when all
$c_k$ vanish. Otherwise we assume $\int_M f\chi^n\wedge\tau\geq0$
and $f>-d_{\rm DP}$, where $d_{\rm DP}>0$ is the constant in
\eqref{eq:pde-threshold}, following Datar and Pingali~\cite{DP}.

\begin{transverseconjecture}
Under these hypotheses, for every leaf dimension $d\geq1$, the
following assertions are equivalent.
\begin{enumerate}[(i)]
\item Equation~\eqref{eq:main} has a smooth basic solution whose
form $\Omega$ satisfies the cone condition
\begin{equation}\label{eq:cone}
 n\Omega^{n-1}-\sum_{k=1}^{n-1}k c_k
        \chi^{n-k}\wedge\Omega^{k-1}>0 .
\end{equation}
\item The class $[\omega_0]_B$ contains a transverse K\"ahler form
satisfying \eqref{eq:cone}.
\item For every proper irreducible closed foliated analytic subset
$V$ of transverse complex codimension $p$, $1\leq p\leq n-1$,
\begin{equation}\label{eq:numerical}
 \int_{V_{\rm reg}}\left[
     \binom np\omega_0^{n-p}
     -\sum_{k=p}^{n-1}c_k\binom kp
           \chi^{n-k}\wedge\omega_0^{k-p}\right]\wedge\tau>0 .
\end{equation}
\end{enumerate}
The solution form in \textup{(i)} is unique in its basic class.
The potential is unique under the normalization $\sup_M\vp=0$.
\end{transverseconjecture}

For $d>1$, the factor $\tau$ in \eqref{eq:numerical} integrates
over the $d$ leaf directions of $V_{\rm reg}$. For a Sasaki Reeb
foliation it is the contact form $\eta$. In the latter setting,
Feng and Zheng had already asked for a numerical criterion for
transverse Hessian quotient equations~\cite[Question~6.1]{FZ}.
To see the overlap, take $\chi=\tfrac12d\eta$, $f=0$, and let
$c_\ell>0$ be the only nonzero coefficient. Then \eqref{eq:main}
becomes
$$
 \Omega^n=c_\ell\,\chi^{n-\ell}\wedge\Omega^\ell .
$$
This is the case $k=n$ of their $(k,\ell)$-quotient question.
For $\ell=n-1$ it gives the transverse $J$-equation. The conjecture
above extends this top-degree case to sums of mixed powers, a
prescribed basic function $f$, and foliations with higher-dimensional
leaves.

For a compact homologically orientable transversely K\"ahler foliation
with oriented leaves of arbitrary dimension, we show that, the generalized Monge--Amp\`ere equation admits a smooth positive basic solution precisely when the prescribed basic K\"ahler class contains a representative satisfying the cone
condition. For the Reeb foliation of a compact Sasaki manifold, we
further show that this cone condition is equivalent to explicit
intersection inequalities on every proper irreducible closed foliated
subvariety of positive transverse dimension, including when the Reeb
flow is irregular.

\begin{thm}\label{thm:pde}
Let $(M,\mathcal F,\tau)$ and the data of \eqref{eq:main} satisfy
the hypotheses above. Then the following are equivalent.
\begin{enumerate}[(i)]
\item Equation~\eqref{eq:main} admits a smooth positive basic
solution in $[\omega_0]_B$.
\item The class $[\omega_0]_B$ contains a transverse K\"ahler
form satisfying \eqref{eq:cone}.
\end{enumerate}
Every positive solution satisfies \eqref{eq:cone}. Its form is
unique, and its potential is unique when $\sup_M\vp=0$.
\end{thm}

\begin{thm}\label{thm:main}
Let $(S,\sF,\eta)$ be a compact connected Sasaki manifold with its Reeb
foliation. Then assertions \textup{(i)}--\textup{(iii)} of the
conjecture are equivalent, with $(M,\tau)=(S,\eta)$. In particular,
the numerical criterion holds also when the Reeb flow is irregular.
\end{thm}

A higher-dimensional case follows at once. Let $L$ be a compact
connected oriented manifold of positive dimension and give $S\times L$
the product of the Reeb foliation with the foliation of $L$ by its
single leaf. Every basic form comes from $S$, and every closed
foliated analytic subset is of the form $V\times L$. With
$\tau=\eta\wedge\mathrm{vol}_L$ (pullbacks understood), each
integral in \eqref{eq:numerical} is $\mathrm{Vol}(L)$ times the
corresponding integral on $S$. Theorem~\ref{thm:main} therefore
gives the full characterization for these product foliations in
every leaf dimension $d>1$. For a general foliation, the implication
from the numerical inequalities to a strict cone representative
remains conjectural.

The another reason for proving Theorem~\ref{thm:pde} in this generality
also appears in the proof of Theorem~\ref{thm:main}. A resolution
of a foliated subvariety carries a homologically orientable
transversely K\"ahler foliation, so the analytic theorem applies
there. On the resolution we use the numerical inequality for the
subvariety to concentrate mass along a foliated divisor. This is
the step that allows the construction of a strict cone
representative to proceed by induction on transverse dimension.

\subsection*{Acknowledgments}
This work was supported by the Villum Foundation, grant no. 60786.

\subsection*{Disclosure of generative AI use:}
The author used AI to help revise the manuscript, check steps in the proofs, and improve the language and presentation. The author takes responsibility for the final text and the mathematical arguments.

\section{Preliminaries}\label{sec:prelim}
We recall the transverse geometric notions needed for the equation and
for resolutions. The descriptions of foliated subvarieties, basic line
bundles and equivariant blow-ups follow our numerical characterization
paper~\cite{Sasaki}. The formulas for transverse currents and the basic
Poincar\'e--Lelong identity are included for convenience.

For Sasakian geometry see~\cite{BG}; for Riemannian foliations see~\cite{Mol}.
\begin{defn}\label{foliation}
\begin{enumerate}
\item A \emph{$k$-dimensional foliation} on a manifold $X$ is described by
\begin{itemize}
    \item an open cover $X=\bigcup_i U_i$,
    \item a smooth manifold $N$ of dimension $\dim X-k$ and smooth submersions $\ga_i\colon U_i\to N$, and
    \item local diffeomorphisms $\pi_{ij}$ of transversals on overlaps such that $\pi_{ij}\circ\ga_i=\ga_j$ wherever both sides are defined.
\end{itemize}
\item The foliation is \emph{transversely holomorphic} if $N$ is a complex manifold and the changes of transverse coordinates $\pi_{ij}$ are holomorphic.
\end{enumerate}
\end{defn}	

In the transversely holomorphic case, we may identify each $U_i$ with an open subset of $\RR^k\times\CC^m$, where $m=(\dim_{\RR}X-k)/2$. We call such a chart a \emph{foliated coordinate chart}.

Let $\mathcal{G}$ be a foliation of dimension $k$ and real codimension $n$ on a manifold $M$. The foliation is \emph{Riemannian}
if $M$ admits a bundle-like Riemannian metric $g$. Equivalently, the
holonomy maps between local transversals are local isometries with respect
to a transverse Riemannian metric.

More explicitly, the metric induced by $g$ on the normal bundle
$Q=TM/T\mathcal{G}$ is invariant under holonomy. In a foliated chart with
transverse coordinates $(x^1,\ldots,x^n)$, this means that the transverse
part of the metric can be written as
$$
g_Q=\sum_{i,j=1}^{n} g_{ij}(x)\,dx^i\otimes dx^j,
$$
where the coefficients $g_{ij}$ depend only on the transverse coordinates.
A Riemannian metric with this property is called a \textit{bundle-like
metric}.
\subsection*{The K\"ahler cone and the Sasakian structure}

Let $(S,g)$ be a Riemannian manifold and define its cone by
\[
C(S)=(0,\infty)\times S,\qquad
\bar g=dr^2+r^2g,
\]
where $r$ is the radial coordinate and $\bar g$ is the cone metric. The
hypersurface $r=1$ is a copy of $S$, while the projection
$p\colon C(S)\to S$ forgets the radial coordinate. If the cone is K\"ahler, we call $(S,g)$ a \emph{Sasaki manifold}. Writing $\dim_{\mathbb C}C(S)=n+1$, we have $\dim_{\mathbb R}S=2n+1$.

Let $J$ denote the complex structure on the cone and $\bar\nabla$ its
Levi-Civita connection. The K\"ahler condition gives
\[
\bar\nabla J=0,
\]
and the K\"ahler form
\[
\Omega(U,V)=\bar g(JU,V)
\]
is parallel as well. The induced characteristic vector field on $S$ is
\[
\xi=\left.J(r\partial_r)\right|_{r=1}.
\]
Because $J(r\partial_r)$ is orthogonal to the radial direction, it is
tangent to the slice $r=1$. With the usual Sasakian normalization,
$\xi$ is the unit Reeb vector field. Its flow defines the Reeb foliation $\sF_\xi$.

The radial field $r\partial_r$ and its image $\xi=J(r\partial_r)$ preserve the cone complex structure, so
\[
\mathcal L_{r\partial_r}J=0,\qquad
\mathcal L_{\xi}J=0.
\]
For compact $S$, the closure of the Reeb flow in the isometry group is a torus $\mathbb T$. Its complexification $\mathbb T_{\CC}$ acts holomorphically on the cone. Let $\mathcal R(C(S))$ denote the coordinate ring of the affine cone (see Section~\ref{sec:blow up}). It has the weight decomposition
$$\mathcal{R}(C(S))=\bigoplus_{\al\in\sW}\mathcal R_\al,$$
where $\sW\subset\mathfrak t^*$ is the set of weights and $\mathcal R_\al$ is the weight space for the character $\chi_\al$. With our convention for the infinitesimal action,
$$\sL_\zeta f=\ii\al(\zeta)f,\qquad \zeta\in\mathfrak t,\quad f\in\mathcal R_\al.$$
The Sasaki cone in $\mathfrak t$ is
$$\mathfrak t^+=\{\zeta\in\mathfrak t : \al(\zeta)>0\text{ for every }\al\in\sW\setminus\{0\}\}.$$
Each element of $\mathfrak t^+$ determines a Reeb vector field. For the given Reeb field $\xi$, let $\eta=g(\xi,\cdot)$ be its dual one-form, and let $\sD=\ker\eta$ be the contact distribution. Then $TS=\sD\oplus L_\xi$, where $L_\xi$ is the line spanned by $\xi$. Define $\Phi$ on $TS$ by
$$\Phi|_{\sD}=J|_{\sD},\qquad \Phi|_{L_\xi}=0.$$
We have $\Phi^2=-\mathrm{id}+\xi\otimes\eta$. The transverse K\"ahler form $\omega$ is determined by
\[\label{def:tran metric}\omega(X,Y)=g(\Phi X,Y)=\tfrac12 d\eta(X,Y).\]
It is closed, and the Riemannian volume form is $dV_g=\omega^n\wedge\eta/n!$.
\begin{defn}
Let $M$ be a transversely complex manifold with foliation $\sG$, and let $V\subseteq M$ be a closed subset. We call $V$ a \emph{$\sG$-foliated subvariety}, or simply a \emph{foliated subvariety}, if every $p\in V$ has a foliated neighborhood $U_p$ with finitely many basic holomorphic functions $f_1,\ldots,f_r\in\mathcal O_{\sG}(U_p)$ such that $$
V\cap U_p= \{x\in U_p : f_1(x)=\cdots=f_r(x)=0\}
$$
and at every smooth point
$p\in V_{\mathrm{reg}}$,
$$
T_p\sG=T_p(\sG|_V)=T_pV\cap T_p\sG.
$$
\end{defn}
Equivalently, in the notation of Definition~\ref{foliation}, a foliated subvariety is locally the inverse image under $\ga_i$ of an analytic subset of $N$. Its \emph{transverse complex dimension} is the complex dimension of this transverse analytic subset.
\begin{defn}
	A $p$-form $\al$ on a foliated manifold $(M,\sG)$ is called a
	\textit{basic form} if
	$$
    \iota_v\alpha=0 \quad\text{and}\quad \sL_v\alpha=0 \qquad\text{for all }v\in\Gamma(T\sG).
	$$
\end{defn}
The transverse K\"ahler form $\omega$ in~\eqref{def:tran metric} is basic. More generally, a transversely holomorphic foliation has a holonomy-invariant complex structure on the normal bundle $TM/T\sG$. In a foliated chart, it is the pullback of the complex structure on the transverse coordinate domain.

Cartan's formula shows that the exterior derivative preserves basic forms. Let $\Omega_B^k(M,\RR)$ denote the space of real basic $k$-forms. Its cohomology is
$$
H^k_B(M,\RR):=
\frac{
\ker(d:\Omega^k_B(M,\RR)\to\Omega^{k+1}_B(M,\RR))
}{
\operatorname{im}(d:\Omega^{k-1}_B(M,\RR)\to\Omega^k_B(M,\RR))
}.
$$
The transverse complex structure gives a type decomposition
\[
  \Omega_B^r(M,\CC)
  =\bigoplus_{p+q=r}\Omega_B^{p,q}(M)
\]
and a decomposition
$$
  d_b=d|_{\Omega_B^r(M,\CC)}=\db+\dbarb,
$$
where the basic Dolbeault operators
$\db\colon\Omega_B^{p,q}(M)\to\Omega_B^{p+1,q}(M)$ and
$\dbarb\colon\Omega_B^{p,q}(M)\to\Omega_B^{p,q+1}(M)$ are given by
$$
\db\alpha := (d\alpha)^{p+1,q},
\qquad
\dbarb\alpha := (d\alpha)^{p,q+1}.
$$

We fix the normalization
\begin{equation}\label{eq:dc-convention}
  d_b^c:=\frac{\ii}{4\pi}(\dbarb-\db),
  \qquad
  d_bd_b^c=\nddbarb
\end{equation}
on basic forms.

\begin{defn}\label{tr kahler}
A transversely holomorphic foliated manifold $(M,\sG)$ is \emph{transversely K\"ahler} if it admits a smooth, closed, real basic $(1,1)$-form $\omega$ that is positive definite in the transverse directions. We call $\omega$ a \emph{transverse K\"ahler form}.
\end{defn}

\begin{defn}
Let $X$ be a compact manifold of real dimension $m+k$ with a $k$-dimensional foliation $\sG$. The foliation is \emph{homologically orientable} if $H_B^m(X,\RR)\ne 0$.
\end{defn}

On a compact Sasaki manifold, $[(d\eta)^n]_B\ne 0$, so the Reeb foliation is homologically orientable. On a compact homologically orientable transversely K\"ahler manifold, basic forms satisfy the $\db\dbarb$-lemma, the Lefschetz decomposition, and the Hodge theorem and the Hard - Lefschetz theorem. See~\cite{EK,BG}.

\begin{rem}\label{rem:top-basic}
For a connected compact homologically orientable transversely K\"ahler
foliation of transverse complex dimension $n$,
$$
 \dim_{\RR}H_B^{n,n}(M,\RR)=1\qquad\text{(transverse Hodge duality~\cite{EK}).}
$$
The top-degree integration functional is
$[\alpha]_B\longmapsto\int_M\alpha\wedge\tau$, where $\tau$
is the characteristic form of a taut bundle-like metric.
Indeed, the tautness criterion of Masa~\cite{Masa} and Rummler's
formula~\cite{Rummler} give
$d\tau\in F^2\Omega^{k+1}(M)$, with $F^2$ denoting forms containing
at least two transverse covectors. Consequently, for a basic form
$\beta$ of transverse degree $2n-1$,
$$
 \int_M d_b\beta\wedge\tau
 =\int_M d(\beta\wedge\tau)+\int_M\beta\wedge d\tau=0.
$$
Here the second integrand vanishes because it has transverse
degree at least $2n+1$, and the first is exact.
This is the basic Stokes formula required to integrate~\eqref{eq:main}.
For the original Sasaki manifold we take $\tau=\eta$; on an
equivariant resolution we take $\tau=\hat\eta$ as constructed below.
\end{rem}

\subsection*{Basic currents and extension}
We recall the properties of basic currents used in the transverse analogues of the arguments in~\cite{DP}.

\begin{defn}
A current $T$ on $M$ is \emph{basic} if it is horizontal and invariant along the leaves, that is, if
$$
\iota_vT=0\qquad\text{and}\qquad \mathcal L_vT=0
\qquad\text{for all }v\in\Gamma(T\sG).
$$
Here contraction and the Lie derivative are defined by duality on compactly supported test forms.
\end{defn}
    In a foliated coordinate chart
    $(t^1,\ldots,t^k;x^1,\ldots,x^n)$, a basic current of degree $p$
    can be written locally as
    $$
    T=\sum_{i_1<\cdots<i_p}
    T_{i_1,\ldots,i_p}\, dx^{i_1}\wedge\cdots\wedge dx^{i_p},
$$
where the coefficients $T_{i_1,\ldots,i_p}$ are distributions.
The basicness condition implies
$$
\frac{\partial T_{i_1,\ldots,i_p}}{\partial t^\alpha}=0,
\qquad 1\leq \alpha\leq k.
$$
Thus the coefficients depend only on the transverse coordinates.

\begin{defn}
Let $(M,\sG)$ be a compact homologically orientable transversely K\"ahler manifold. Fix a transverse K\"ahler form $\omega$, and let $\al$ be a smooth closed real basic $(1,1)$-form representing $[\al]\in H_B^{1,1}(M,\RR)$.
\begin{itemize}
	\item The class $[\alpha]$ is called \emph{transverse K\"ahler} if it admits a
	basic K\"ahler representative. Equivalently, there exists a smooth
	basic function $\varphi$ such that
	$$
	\alpha+\ddbarb\varphi>0
	$$
	on $M$.

	\item The class $[\alpha]$ is called \emph{transverse nef} if, for every
	$\varepsilon>0$, there exists a smooth basic function
	$\varphi_\varepsilon$ satisfying
	$$
    \alpha+\ddbarb\varphi_\varepsilon
	\geq -\varepsilon\omega
	$$
    on $M$.

	\item The class $[\alpha]$ is called \emph{transverse big} if it contains a
	basic K\"ahler current. That is, there exists a closed basic current
	$T\in[\alpha]$ such that
	$$
	T\geq\varepsilon\omega
	$$
	weakly as currents on $M$, for some $\varepsilon>0$.

	\item The class $[\alpha]$ is called \emph{transverse pseudoeffective} if it
	contains a closed, positive basic current.
\end{itemize}

\end{defn}

\begin{defn}
A subset $E\subset M$ is \emph{locally complete transversely pluripolar} if each $x_0\in M$ has a neighborhood $\Omega$ and a basic plurisubharmonic function $u\in L^1_{\mathrm{loc}}(\Omega)$ such that $E\cap\Omega=\{u=-\infty\}$. We use this local meaning below.
\end{defn}

\begin{defn}
A closed positive basic $(1,1)$-current $T$ on a transversely K\"ahler manifold $(M,\sG)$ has \emph{analytic singularities} if, near every point of $M$, it admits a local potential of the form $$
T = \ddbarb\varphi,
\qquad
\varphi = c\log\!\left(\sum_{j=1}^{N}|f_j|^{2}\right)+u,
$$
where $c>0$, the $f_j$ are basic holomorphic functions, and $u$ is basic and locally bounded.
\end{defn}
For a homologically orientable transversely K\"ahler
foliation, we take $\sigma$ to be the characteristic leafwise $k$-form of a taut bundle-like metric. 
Its exterior derivative $d\sigma$ is a $(k+1)$-form.
Since the leaves are minimal for this metric, Rummler's
formula~\cite[Prop.~1, p.~227]{Rummler} gives
$$
 d\sigma(X_1,\ldots,X_k,V)=0
 \qquad (X_1,\ldots,X_k\in T_x\sG,\quad V\in T_xM).
$$
Thus, in a local coframe adapted to the foliation, every nonzero term
of $d\sigma$ contains at least two transverse covectors, that is,
two factors that vanish on $T\sG$.
Consequently
$\int_M d_b\beta\wedge\sigma=0$ for every basic form $\beta$
of transverse degree $2n-1$. In general $d\sigma$ need not be basic.
For the one-dimensional lifted Reeb flow we use the more specific form
$\hat\eta$ defined in Section~\ref{sec:blow up}$,$ for which
$d\hat\eta$ is basic.
Let $(M,\sG,\sigma)$ be a transversely holomorphic foliated manifold of transverse complex dimension $n$ and leaf dimension $k$, equipped with this characteristic form. A foliated subvariety $V$ of transverse codimension $p$ defines a closed positive basic integration current $[V]$ of bidegree $(p,p)$. On basic test forms it is represented by the pairing
$$\langle[V],\be\rangle=\int_{V_{\mathrm{reg}}}\be\wedge\sigma,
\qquad \be\in\Omega^{n-p,n-p}_{B,c}(M).$$
For a proper intersection of foliated analytic cycles, we use the integration current of the intersection cycle with its multiplicities. For two irreducible foliated subvarieties $V_1,V_2\subset M$ which intersect properly, we define the wedge of currents as follows: $$[V_1]\wedge[V_2]=[V_1\cap V_2].$$

The following compactness statement is proved in \cite{ZZ} and we state it without proof.
\begin{lem}\label{lem:weak conv}
Let $M$ be compact and let $\mathcal G$ be a transversely holomorphic foliation of complex codimension $n$. Fix a transverse Hermitian form $\omega$ and a leafwise volume form $\sigma$. If $f$ is a positive continuous function on $M$, then the following set of positive basic currents of bidimension $(p,p)$
$$
\mathcal{T}
:=
\left\{
T\in\mathcal{D}_{p,p}^{\prime +}(M/\mathcal{G})
\;\middle|\;
\int_M f\,T\wedge \omega^p\wedge\sigma\leq 1
\right\}
$$
is weak-* compact and weak-* sequentially compact.
\end{lem}

\begin{rem}\label{rem:limit-potentials}
We also use compactness of positive basic currents in a fixed class.
Suppose $A_j=\alpha_j+\ddbarb u_j\geq0$, where $\alpha_j\to\alpha$
smoothly and $u_j$ are basic functions normalized by
$\sup_Mu_j=0$. The lower bound $\ddbarb u_j\geq-C\theta$
and the Green formula for a taut bundle-like metric give
$\int_M|u_j|\theta^n\wedge\tau\leq C'$. On each transverse
chart, $u_j+C''|z|^2$ is plurisubharmonic. Local $L^1$
compactness and the global bound yield, after passing to a
subsequence, a basic quasi-plurisubharmonic $u$ with
$$
 A_j\rightharpoonup\alpha+\ddbarb u.
$$
This is the compactness argument used after the mass concentration
estimate in Section~\ref{sec:mass}.
\end{rem}

The classical Skoda--El Mir theorem applies on each transverse coordinate domain. The resulting currents agree under the changes of transverse coordinates, which gives the following statement.
\begin{thm}\label{thm:Skoda ElMir}
Let $T$ be a closed positive basic current of bidimension $(p,p)$ on $X$, and let $E\subset X$ be a closed locally complete transversely pluripolar set. Then both $\mathbf{1}_ET$ and $\mathbf{1}_{X\setminus E}T$ are closed positive basic currents.
\end{thm}

\subsection*{Equivariant blow-ups of Sasaki manifolds}\label{sec:blow up}
Let $Y=C(S)\cup\{y_0\}$ be the cone over a compact Sasaki manifold $(S,g,\xi)$ with its vertex $y_0$ adjoined. Let $\mathbb T$ be the closure of the Reeb flow in the isometry group of $S$. The torus acts holomorphically on $Y$ and transversely holomorphically on $S$. We use the equivariant affine model of the completed Sasaki cone, with the vertex at the origin and the torus acting diagonally on $\CC^N$. See the description in \cite{CS}, and~\cite{DS}. For $H^1(S,\RR)=0$, such a realization is also given in~\cite{CS}. Denote the projective closure of $Y$ by $\overline Y$.
    
Let $V\subset S$ be a closed foliated analytic subset. Invariance under the Reeb flow and closedness imply that $V$ is $\mathbb T$-invariant. Its cone $W=C(V)\cup\{y_0\}$ is also invariant. To see its algebraicity in the affine embedding, choose a rational Reeb vector in $\mathfrak t^+$. The associated $\CC^*$ acts with positive integral weights after rescaling. The punctured analytic cone $C(V)$ is invariant under this action, since it is complex analytic and $\mathbb T$-invariant. Its image in the weighted projective quotient is a closed analytic subset, as one sees in the local finite quotient charts. By Chow's theorem applied to a projective embedding of that quotient, the image is algebraic, and hence so is its affine cone $W$. Choose a $\mathbb T$-equivariant embedded resolution of the pair $(\overline Y,\overline W)$, denoted by $\pi\colon X\to\overline Y$, as in~\cite{Kollar}. Set $\widetilde Y=\pi^{-1}(Y)$ and let $\widetilde W$ denote the strict transform of $\overline W$ over $Y$.

Equivariance lifts the torus action to $\widetilde Y$. Away from $\pi^{-1}(y_0)$, the lifted fields $\xi$ and $-J\xi$ are nowhere zero, since they project to the corresponding nowhere-vanishing fields on $Y\setminus\{y_0\}$. Choose a $\mathbb T$-invariant K\"ahler form $\hat\chi$ on $X$ and write $h=\hat\chi(\cdot,J\cdot)|_{\widetilde Y}$.

The quotient $\widetilde S=(\widetilde Y\setminus\pi^{-1}(y_0))/\RR_+$ by the lifted radial flow identifies with $\pi^{-1}(S)$. Put $\widetilde V=\widetilde W\cap\widetilde S$. The map $\pi\colon\widetilde S\to S$ is transversely holomorphic and sends $\widetilde V$ onto $V$. Its restriction to $\widetilde V$ resolves $V$. The lifted Reeb field generates a foliation $\widetilde{\sF}_\xi$ on $\widetilde S$.

Let $\tilde\omega=\pi^*\omega$, and define a characteristic one-form by
$$\hat\eta=\frac{h(\xi,\cdot)}{h(\xi,\xi)}.$$
Then $\hat\eta(\xi)=1$ and $\mathcal L_\xi\hat\eta=0$, so $d\hat\eta$ is basic. The form $\hat\eta-\pi^*\eta$ is horizontal, hence its wedge product with $\tilde\omega^n$ vanishes. As $\pi$ has degree one, this gives
$$\int_{\tilde S}\tilde\omega^n\wedge\hat\eta=\int_S\omega^n\wedge\eta>0.$$
By Stokes' theorem, $[\tilde\omega^n]_B\ne0$, proving homological orientability; we collect these arguments and state them as a succeeding corollary, which was also proved in ~\cite{SivaramHessian}.

\begin{cor}\label{cor:h orientable}
The foliated manifold $(\tilde S,\tilde{\sF}_\xi)$ is transversely K\"ahler and homologically orientable.
\end{cor}
A compact smooth foliated submanifold $Z$ of the resolved flow
inherits the transverse complex structure and the restricted transverse
K\"ahler form. The restriction of $\hat\eta$ satisfies the same
characteristic identities; moreover
$\int_Z\omega_Z^m\wedge\hat\eta>0$, so this induced
one-dimensional foliation is homologically orientable. We use this
for the smooth strict transforms of foliated subvarieties.
For the construction of transverse K\"ahler metric on $(\tilde{S},\sF_\xi,\hat{\eta})$, see \cite{B20}, also Theorem \ref{thm:bigness} at the end of this section.

\subsection*{Basic line bundles and the Poincar\'e--Lelong formula}
We first recall the relevant bundle structures on foliated manifolds. For further details, see~\cite{Sasaki}.
\begin{defn}\label{def:basic bundle}
Let $(M,\sF)$ be a foliated manifold. A \emph{basic vector bundle} of rank $r$ over $(M,\sF)$ is a smooth complex vector bundle $E$ equipped with an atlas of local trivializations over a foliated cover $M=\bigcup_\alpha U_\alpha$ such that each transition map
$$
f_{\alpha\beta}\colon U_\alpha\cap U_\beta\longrightarrow
\mathrm{GL}_r(\mathbb{C})
$$
is basic, meaning that it is constant on each plaque of the overlap.

If $(M,\sF)$ is transversely holomorphic, a \emph{basic holomorphic structure} on $E$ is given by such an atlas whose transition maps are transversely holomorphic.
\end{defn}

\begin{defn}\label{def:basic section}
Let $E \to M$ be a basic vector bundle of rank $r$. An $E$-valued differential form
$\nu\in\Omega^*(M;E)$ is \emph{basic} if in every local basic trivialization its coefficient forms are basic. Thus $\nu|_{U_\alpha}\in\Omega_B^*(U_\alpha)\otimes\CC^r$. In degree zero this defines a \emph{basic section}.
\end{defn}

\subsection*{The transverse Dolbeault operator}
	
	A basic holomorphic structure on $E$ induces an operator
	$$
	\dbar_{b,E}:\Omega_B^{p,q}(M;E)
	\longrightarrow\Omega_B^{p,q+1}(M;E).
	$$
    In a basic holomorphic frame, this operator applies $\dbarb$
	to each coefficient form. Equivalently, for a basic scalar
	form $\omega\in\Omega_B^{p,q}(M)$ and a basic section $s$,
	$$	\dbar_{b,E}(\omega\otimes s)
    =(\dbarb\omega)\otimes s
	+(-1)^{p+q}\omega\wedge\dbar_{b,E} s. $$
	It satisfies the integrability condition
	$$
	\dbar_{b,E}^{\,2}=0.
	$$
	
    Conversely, suppose that the exterior covariant derivative of a connection $\nabla$ on $E$ preserves local basic $E$-valued forms and decomposes on such forms as
	$$
	\left.\nabla\right|_{\Omega_B^*(M,E)}
	=\nabla'+\nabla'',
	$$
	with
	$$
    \nabla'\colon\Omega_B^{p,q}(M;E)\longrightarrow\Omega_B^{p+1,q}(M;E),
	\qquad
	\nabla'':
	\Omega_B^{p,q}(M;E)\longrightarrow\Omega_B^{p,q+1}(M;E).
	$$
    If $(\nabla'')^2=0$,
	then there is a unique basic holomorphic structure on $E$,
	compatible with its given basic structure, for which
	$$
	\dbar_{b,E}=\nabla''.
	$$
This is the transverse analogue of the integrability criterion for holomorphic vector bundles~\cite{Kob}.
\subsection*{Flat partial connections}
	Let $E\to M$ be a smooth complex vector bundle over a
	foliated manifold $(M,\sF)$. A
	\emph{partial connection along }$\sF$ is a
	$\CC$-linear differential operator
	$$
	D:\Gamma(E)\longrightarrow
	\Gamma\bigl(E\otimes_{\CC}(T\sF_{\CC})^*\bigr)
	$$
	satisfying
	$$
	D_X(fs)=X(f)s+fD_Xs
	$$
	for every smooth complex-valued function $f$, every smooth
	section $s$, and every leafwise vector field $X$.
	
	Since $T\sF$ is involutive, the curvature of $D$ is defined by
	$$
	R^D(X,Y)s :=D_XD_Ys-D_YD_Xs-D_{[X,Y]}s,
	\qquad X,Y\in\Gamma(T\sF).
	$$
	The partial connection is \emph{flat} if $R^D=0$.
	
	Equivalently, extend $D$ by the covariant exterior derivative
	to the spaces of leafwise forms
	$$
	\Omega_{\sF}^k(M;E)
	:=\Gamma\!\left(E\otimes_{\CC}\Lambda^k(T\sF_{\CC})^*	\right).
	$$
	Then flatness is the condition
	$$	
    D^2=0,	\qquad	D:\Omega_{\sF}^k(M;E)\longrightarrow \Omega_{\sF}^{k+1}(M;E).
	$$

	Suppose now that $E$ is equipped with a basic structure.
	There is a canonical partial connection
	$$
		D:\Gamma(E)\longrightarrow
		\Gamma\bigl(E\otimes_{\CC}(T\sF_{\CC})^*\bigr)
		\label{eq:canonical-partial-connection}
	$$
	defined, in a local basic frame $e_1,\ldots,e_r$, by
	$$
	D_X\!\left(\sum_{j=1}^r f^j e_j\right)
	=\sum_{j=1}^r X(f^j)e_j.
	$$
	This formula is independent of the basic frame, since the
	transition matrices are constant in leafwise directions.
	In particular, for a basic section $s$ and an arbitrary
	smooth function $f$,
	$$
	D_X(fs)=X(f)s.
	$$
	Thus a section $s\in\Gamma(E)$ is basic if and only if $Ds=0$.

	In basic frames, $D$ acts by ordinary differentiation along
	the leaves. Its extension to leafwise forms therefore
	satisfies $D^2=0$. Thus the canonical partial connection
	is flat.

Conversely, let $D$ be a flat partial $\sF$-connection on
	$E$. By Rawnsley's local trivialization
	theorem~\cite{Sasaki}, there are local frames consisting
	of sections $s$ satisfying $Ds=0$.
	
	The transition functions between these frames are basic,
	so these frames determine a basic vector bundle structure
	on $E$. Consequently, basic vector bundle structures on
	$E$ correspond to flat partial $\sF$-connections on $E$.
\begin{defn}
An ordinary connection $\nabla\colon\Gamma(E)\to\Omega^1(M;E)$ is a \emph{basic connection} if its exterior covariant derivative preserves local basic $E$-valued forms. Explicitly, for every open set $U\subset M$ and every $k\geq 0$,
	$$
	\nabla\bigl(\Omega_B^k(U;E)\bigr)
	\subset\Omega_B^{k+1}(U;E).
	$$
\end{defn}
    On basic forms, the Leibniz rule becomes
	$$
	\nabla(\omega\wedge u)
	=d_b\omega\wedge u+(-1)^k\omega\wedge\nabla u,
	\qquad \omega\in\Omega_B^k(M).
	$$
In each local basic frame, the connection matrix consists of basic one-forms. In particular, the restriction of $\nabla$ to $T\sF$ is the canonical flat partial connection.
\begin{defn}
    A Hermitian metric $h$ on $E$ is \emph{basic} if its matrix
	in basic frames has basic entries. Equivalently, $D$
    preserves $h$, meaning that for every real leafwise vector field $X$ and smooth sections $s_1,s_2$,
	$$
	X\bigl(h(s_1,s_2)\bigr)
	=h(D_Xs_1,s_2)+h(s_1,D_Xs_2).
	$$
\end{defn}

    Suppose that $E$ admits a basic connection $\nabla$.
	Its curvature is a basic $\text{End}(E)$-valued two-form,
	$$
	R^\nabla:=\nabla^2
	\in\Omega_B^2(M;\text{End}(E)).
	$$
	
	Define the \emph{basic Chern forms}
	$$
	c_k(E,\nabla)\in\Omega_B^{2k}(M),
	\qquad 1\leq k\leq r,
	$$
	by the identity
	$$
	\det\!\left(I-\frac{R^\nabla}{2\pi i}\right)
	=1+\sum_{k=1}^r c_k(E,\nabla),
	$$
	where $c_k(E,\nabla)$ is the component of differential-form
	degree $2k$, and products of differential forms are
	wedge products.

    As in ordinary Chern--Weil theory, each $c_k(E,\nabla)$
	is closed, and its class in basic cohomology is independent
	of the choice of basic connection for the fixed basic
	structure on $E$.
	
	The \emph{$k$-th basic Chern class} is therefore
	$$
	c_{k,B}(E):=[c_k(E,\nabla)]_B
	\in H_B^{2k}(M,\CC).
	$$
\begin{rem}
A bundle admitting a basic connection need not admit a basic Hermitian metric. If $E$ admits a basic Hermitian metric and a compatible basic connection, the classes $c_{k,B}(E)$ are independent of both choices.
\end{rem}

The following example specializes~\cite{Sasaki} to a unitary connection.
\begin{ex}\label{ex:line}
Let $(S,\sF_\xi,\xi,\eta,g)$ be a Sasaki manifold, let $\omega=\tfrac12d\eta$, and fix $\lambda\in\RR$. Equip the smooth trivial line bundle $L_\lambda=S\times\CC$ with its constant Hermitian metric $h$ and unit frame $e$. The unitary connection
$$\nabla^\lambda=d-\ii\lambda\eta$$
has curvature $R^{\nabla^\lambda}=-\,\ii\lambda\,d\eta$ of basic type $(1,1)$. Its restriction to the Reeb direction defines the leafwise flat connection
$$D^\lambda_\xi(fe)=(\xi(f)-\ii\lambda f)e.$$
The vanishing of the $(0,2)$ curvature and of $\iota_\xi R^{\nabla^\lambda}$ gives the induced basic holomorphic structure. With the normalization~\eqref{eq:dc-convention}, its first Chern form is
$$c_{1,B}(L_\lambda,h)=\frac{\ii}{2\pi}R^{\nabla^\lambda}
=\frac{\lambda}{2\pi}d\eta=\frac{\lambda}{\pi}\omega.$$
\end{ex}
Homogeneous holomorphic functions on the cone give basic holomorphic sections of these line bundles. Their zeros will supply the divisors used below.
\begin{lem}\label{lem:cone-function}
Let $F\in\sO(C(S))$ be homogeneous of real weight $\lambda$, so that $\sL_{r\partial_r}F=\lambda F$. Then $\sL_\xi F=\ii\lambda F$.
    Consequently, the cone hypersurface $D_F:=\{F=0\}$ is invariant under both
    radial dilations and the Reeb flow, and
    $$  H_F:=D_F\cap\{r=1\}=D_F\cap S    $$
is a foliated analytic hypersurface of $S$ whenever $F$ is nonzero and $H_F$ is nonempty.
\end{lem}

\begin{proof}
Since $dF$ is complex linear and $\xi=J(r\partial_r)$ on the cone,
$$\sL_\xi F=dF(Jr\partial_r)=\ii\,dF(r\partial_r)=\ii\lambda F.$$
If $\varphi_t$ is the Reeb flow, integration gives $F\circ\varphi_t=e^{\ii\lambda t}F$. Radial homogeneity likewise gives $F(\rho r,x)=\rho^\lambda F(r,x)$ for $\rho>0$. The zero set is therefore invariant under both flows. Restricting to the link gives the assertion.
\end{proof} 
In the frame $e$ of Example~\ref{ex:line}, the section $s=(F|_S)e$ satisfies $D^\lambda_\xi s=0$. It is transversely holomorphic since $F$ is holomorphic and $\eta$ vanishes on the horizontal $(0,1)$ directions. The next proposition identifies the basic class of its divisor.

\begin{prop}\label{prop:basic-PL}
Let $(L,h)$ be a basic Hermitian holomorphic line bundle and let $s$ be a
nonzero basic holomorphic section. As basic currents of type $(1,1)$ we have
\begin{equation}\label{eq:basic-PL}
  [\Div(s)]
  =c_{1,B}(L,h)+\nddbarb\log|s|_h^2.
\end{equation}
In particular,
$$
  [[\Div(s)]]_B=c_{1,B}(L)
$$
in basic cohomology. If $s$ is a nonzero basic holomorphic section of $L^m$, then
\begin{equation}\label{eq:basic-PL-power}
  [\Div(s)]
  =m\,c_{1,B}(L,h)+\nddbarb\log|s|_{h^m}^2,
\end{equation}
and hence
$$
  [[\Div(s)]]_B=m\,c_{1,B}(L).
$$
\end{prop}

\begin{proof}
Choose a foliated chart $U$ and a nowhere-vanishing basic holomorphic frame
$e$ of $L$ over $U$.  Write $s=fe$ and $h_e=|e|_h^2$.  Then
\begin{equation}\label{eq:norm-factorization}
  |s|_h^2=|f|^2h_e.
\end{equation}
The function $\log|f|^2$ is locally integrable. Taking logarithms in~\eqref{eq:norm-factorization} and applying $d_bd_b^c=\nddbarb$ in the sense of distributions gives
\begin{align*}
  d_bd_b^c\log|s|_h^2
  &=\nddbarb\log|f|^2
    +\nddbarb\log h_e.
\end{align*}
On each transverse slice, the ordinary Poincaré--Lelong formula gives
$$
  \nddbarb\log|f|^2
  =[\Div(f)].
$$
Because the changes of transverse coordinates and local frames preserve
both sides, these local identities glue to a global identity of basic
currents. The basic first Chern form satisfies
$$
  \nddbarb\log h_e
  =-c_{1,B}(L,h).
$$
Moreover, $\Div(f)$ is precisely the local expression for $\Div(s)$.
Therefore
$$
  d_bd_b^c\log|s|_h^2
  =[\Div(s)]-c_{1,B}(L,h),
$$
which gives~\eqref{eq:basic-PL}. The $d_b$-exact term vanishes in basic cohomology.

Applying the same identity to $(L^m,h^m)$ and using $c_{1,B}(L^m,h^m)=m\,c_{1,B}(L,h)$ gives~\eqref{eq:basic-PL-power} and its cohomological consequence.
\end{proof}

\begin{prop}\label{prop:one-divisor}
Let $(M,\sF,\xi)$ be a homologically orientable transversely K\"ahler manifold with one-dimensional foliation generated by $\xi$. Choose a one-form $\eta$ with $\eta(\xi)=1$ and $\iota_\xi d\eta=0$. Let $Z\subset M$ be a compact foliated complex submanifold of transverse complex dimension $q$. Let $(L,h)$ be a basic Hermitian holomorphic line bundle and put
$$
  \omega=c_{1,B}(L,h).
$$
Let $s\in H_B^0(M,L^m)$ be a basic holomorphic section whose divisor
$H=\Div(s)$ does not contain any component of $Z$ and intersects $Z$
properly.  If $\gamma$ is a smooth closed basic form of transverse degree
$2q-2$, then
$$
  \int_{Z\cap H}\gamma\wedge\eta
  =m\int_Z\gamma\wedge\omega\wedge\eta.
$$
The intersection on the left is counted with the vanishing multiplicities
of $s|_Z$.
\end{prop}

\begin{proof}
Proper intersection implies that $s|_Z$ is nonzero on each component and that its divisor is the intersection cycle $Z\cdot H$. Proposition~\ref{prop:basic-PL} on $Z$ therefore gives
\begin{equation}\label{eq:restriction-PL}
  [Z\cap H]
  =m\,\omega|_Z+d_bd_b^c u,
  \qquad
  u:=\log|s|_{h^m}^2\big|_Z.
\end{equation}
Pairing this identity with $\gamma\wedge\eta$ gives
\begin{align}
  \int_{Z\cap H}\gamma\wedge\eta
  &=m\int_Z\gamma\wedge\omega\wedge\eta
    +\int_Z\gamma\wedge d_bd_b^c u\wedge\eta.
  \label{eq:paired-PL}
\end{align}
To see that the last term vanishes, take $u_\varepsilon=\log(|s|_{h^m}^2|_Z+\varepsilon)$. This is a globally defined smooth basic function. The basic form $\theta_\varepsilon=\gamma\wedge d_b^cu_\varepsilon$ has transverse degree $2q-1$, so $\theta_\varepsilon\wedge d\eta=0$ on $Z$ by degree. Since $d_b\gamma=0$, Stokes' theorem gives
$$\int_Z\gamma\wedge d_bd_b^cu_\varepsilon\wedge\eta
=\int_Z d(\theta_\varepsilon\wedge\eta)=0.$$
As $\varepsilon\downarrow0$, $u_\varepsilon\to u$ in $L^1_{\mathrm{loc}}$, so $d_bd_b^c u_\varepsilon\to d_bd_b^c u$ as currents. Passing to the limit in the preceding identity proves the assertion by~\eqref{eq:paired-PL}.
\end{proof}

\begin{rem}\label{rem:singular-cycles}
For cycles, the integral is extended by linearity with respect to the multiplicities of the irreducible components. The following theorem treats a possibly singular irreducible component.
\end{rem}

We now obtain the divisor intersection formula for compact foliated subvarieties of a Sasaki manifold.

\begin{thm}\label{thm:one-divisor}
Let $(S,\sF,\eta)$ be a Sasaki manifold and let $Z\subset S$ be a compact foliated subvariety of pure transverse complex dimension $q$. Let $(L,h)$ be a basic Hermitian holomorphic line bundle and put
\[
  \omega=c_{1,B}(L,h).
\]
Let $s\in H_B^0(S,L^m)$ be a basic holomorphic section whose divisor
$H=\Div(s)$ does not contain any component of $Z$ and intersects $Z$
properly.  If $\gamma$ is a smooth closed basic form of transverse degree
$2q-2$, then
\begin{equation}\label{eq:one-divisor}
  \int_{Z\cap H}\gamma\wedge\eta
  =m\int_Z\gamma\wedge\omega\wedge\eta.
\end{equation}
The intersection on the left is counted with the vanishing multiplicities
of $s|_Z$.
\end{thm}
\begin{proof}
By linearity, it suffices to treat irreducible $Z$. The smooth case is Proposition~\ref{prop:one-divisor}. In general, take an equivariant embedded resolution of its cone as in Section~\ref{sec:blow up}. Denote the induced smooth strict transform by $\widetilde Z$ and the resulting proper modification by $\mu\colon\widetilde Z\to Z$. The lifted Reeb field admits the characteristic form $\hat\eta$ constructed there.

Apply Proposition~\ref{prop:one-divisor} on $\widetilde Z$ to the pullback bundle and section, with $\widetilde\gamma=\mu^*\gamma$ and $\widetilde\omega=\mu^*\omega$. Since $\hat\eta-\mu^*\eta$ is horizontal, its wedge product with a basic form of top transverse degree vanishes, both on $\widetilde Z$ and on the regular part of each divisor. We may therefore replace $\hat\eta$ by $\mu^*\eta$ in both integrals. Thus,
$$\int_{Z\cap H}\ga\wedge\eta=\int_{\tilde{Z}\cap\pi^{-1}(H)}\tilde{\ga}\wedge\hat{\eta}=m\int_{\tilde{Z}}\tilde{\ga}\wedge\tilde{\omega}\wedge\hat{\eta}=m\int_{Z}\ga\wedge\omega\wedge\eta.$$
The proper pushforward identities $\mu_*[\widetilde Z]=[Z]$ and $\mu_*[\Div(\mu^*s)]=[Z\cdot H]$ now yield~\eqref{eq:one-divisor}. The latter identity is the projection formula for a Cartier divisor on each transverse chart, including intersection multiplicities.
\end{proof}

The next theorem is in the same spirit of transverse K\"ahler metric construction on the blow-up of the cone obtained in \cite{Sasaki}. But we further prove that this blow-up also pulls back the transverse big classes to transverse big classes.

\begin{thm}\label{thm:bigness}
Let $\pi\colon\widetilde S\to S$ be a composition of equivariant transverse
blow-ups along smooth foliated centers in a compact Sasaki manifold
$(S,\sF_\xi,\xi,\eta,g)$, and let $\omega=\tfrac12 d\eta$.
There exist an effective integral divisor $E$ supported on the exceptional
locus and a basic Hermitian metric $h$ on $\sO(E)$ such that
$$
 \ka=K\pi^*\omega-c_{1,B}(\sO(E),h)>0
$$
for all sufficiently large $K$. In particular, there is a basic function
$\rho$ with logarithmic poles along $E$ such that
$$
 \pi^*\omega+d_bd_b^c\rho\geq \frac{1}{K}\ka.
$$
Consequently, if $[\alpha]$ is transverse big on $S$, then
$\pi^*[\alpha]$ is transverse big on $\widetilde S$.
\end{thm}

\begin{proof}
Suppose first that $\pi$ is a single blow-up with exceptional divisor
$E=\PP(N)$, where $N$ is the transverse normal bundle of the center.
An invariant Hermitian metric on $N$ induces the Fubini--Study metric on
$$
 \sO(-E)|_E=\sO_{\PP(N)}(1).
$$
Extend its dual to a smooth Hermitian metric on $\sO(E)$ and average
over the lifted torus action. The restriction to $E$ is unchanged.
Since the lift preserves the canonical section $s_E$, the resulting
metric $h$ is basic off $E$, hence everywhere by smoothness.

Thus $-c_{1,B}(\sO(E),h)$ is positive on the transverse kernel of
$d\pi$, which is precisely the null space of $\pi^*\omega$.
By compactness, $K\pi^*\omega-c_{1,B}(\sO(E),h)>0$ for $K\gg1$.

The same argument applies to any transverse K\"ahler form on an
intermediate blow-up. Suppose that $\ka$ has been constructed for
$\pi$ and let $p$ be a further blow-up with exceptional divisor $E'$.
Choosing a basic metric $h'$ on $\sO(E')$ as above, we obtain for
every sufficiently large integer $q$
$$
 \begin{aligned}
 0&<q\,p^*\ka-c_{1,B}(\sO(E'),h')\\
  &=qK(\pi\circ p)^*\omega
      -c_{1,B}\bigl(\sO(qp^*E+E'),(p^*h)^{\otimes q}\otimes h'\bigr).
 \end{aligned}
$$
This proves the assertion by induction, since $qp^*E+E'$ is integral
and effective, and increasing the coefficient of $(\pi\circ p)^*\omega$
preserves positivity.

Let $s_E$ denote the canonical basic holomorphic section of the resulting
bundle $\sO(E)$ and set $\rho=K^{-1}\log|s_E|_h^2$. The basic Poincar\'e--Lelong formula gives
$$
 \pi^*\omega+d_bd_b^c\rho=\frac{1}{K}\bigl(\ka+[E]\bigr)\geq\frac{1}{K}\ka.
$$
If $T\in[\alpha]$ satisfies $T\geq\delta\omega$ for some $\delta>0$,
pulling back local transverse potentials gives
$$
 \pi^*T+\delta\,d_bd_b^c\rho\in\pi^*[\alpha],
 \qquad
 \pi^*T+\delta\,d_bd_b^c\rho\geq\frac{\delta}{K}\ka.
$$
Hence $\pi^*[\alpha]$ is transverse big.
\end{proof}

\subsection*{A positive foliated divisor on the resolution}
The following construction refines the blow-up metric argument in
\cite{Sasaki}. The relative ampleness of the exceptional divisor
provides positivity in exceptional directions; a suitable weighted
section of the original Sasaki cone provides the required foliated
divisor. We give both steps because their existence is essential
when applying the auxiliary equation to $\widetilde Z$.

\begin{cor}\label{lem:ind-positive-divisor}
Let $Z\subseteq S$ be an irreducible foliated subvariety of transverse
complex dimension $m\geq1$. Let $Y\subsetneq Z$ be a closed foliated
analytic subset containing the singular locus of $Z$. Suppose that
$\pi\colon\widetilde S\to S$ resolves $(Z,Y)$ by equivariant transverse
blow-ups, with smooth strict transform $\widetilde Z$ and exceptional
locus lying over $Y$.

Let $E_{\rm exc}$ and $h$ be the divisor and metric of
Theorem~\ref{thm:bigness}. For some $K>0$, the transverse K\"ahler form
$$
 \ka=K\pi^*\omega-c_{1,B}(\sO(E_{\rm exc}),h)
$$
restricts to the first Chern form of a basic holomorphic line bundle
on $\widetilde Z$ with a basic Hermitian metric. This bundle has a basic
holomorphic section with nonempty proper zero divisor $D$.

On $S$ itself, the identity map gives such a divisor $D$ with
$\ka=K\omega$ whenever $\dim_{\mathbb C}^{T}S\geq1$.
\end{cor}

\begin{proof}
In the equivariant affine model of the Sasaki cone, include the vertex
in $C(Y)$ and $C(Z)$. These cones are algebraic by Chow's theorem
applied to their images in a quasi-regular weighted projective quotient.
Choose $F\in I(C(Y))\setminus I(C(Z))$. Both ideals are torus invariant,
so some weight component of $F$ has the same property. Take $F$ to be
this component. Its Reeb weight $\lambda$ is positive since $F$ vanishes
at the vertex.

The restriction $s_F=F|_S$ is a basic holomorphic section of the smooth
trivial line bundle $L_\lambda$ with connection $d-\ii\lambda\eta$,
since $\xi F=\ii\lambda F$ and $F$ is holomorphic on the cone. The
constant Hermitian metric has first basic Chern form
$$
 c_{1,B}(L_\lambda)=\frac{\lambda}{2\pi}d\eta=a\omega,
 \qquad a=\frac{\lambda}{\pi}>0.
$$
On the resolution, every component of $E_{\rm exc}$ maps into $Y$.
Hence $\pi^*s_F$ vanishes along each such component, and
$N\Div(\pi^*s_F)\geq E_{\rm exc}$ for $N\gg1$.
Writing $s_{E_{\rm exc}}$ for the canonical section, we obtain
$$
 s=\frac{(\pi^*s_F)^N}{s_{E_{\rm exc}}}
 \ \in\ H^0_B\bigl(\widetilde S,\,
 \pi^*L_\lambda^{\otimes N}\otimes\sO(-E_{\rm exc})\bigr).
$$
The divisor inequality makes $s$ holomorphic across $E_{\rm exc}$.
It is basic and is nonzero at some point of $\widetilde Z$ over
$Z\setminus Y$. With $K=Na$ the induced metric has first Chern
form $\ka>0$ by Theorem~\ref{thm:bigness}. On a projective line
$\ell$ contracted by $\pi$, we have $\int_\ell\pi^*\omega=0$, so the
exceptional term is necessary for positivity there.

For $\pi=\mathrm{id}_S$ and $Z=S$, take any positive-weight regular
function $F$ that is nonzero on the cone, for instance a nonzero
weight coordinate. There is no exceptional locus, so $E_{\rm exc}=0$,
$\sO(-E_{\rm exc})$ has its constant metric, and $s_{E_{\rm exc}}=1$.
Take $N=1$. Then $s=s_F$, $\ka=a\omega$, and $D=\Div(s_F)$.

In both cases let $D=\Div(s|_{\widetilde Z})$. With $\hat\eta$ an
invariant characteristic form of the lifted Reeb field ($\eta$ on $S$),
basic Poincar\'e--Lelong and Stokes' theorem give
$$
 \int_D\ka^{m-1}\wedge\hat\eta
   =\int_{\widetilde Z}\ka^m\wedge\hat\eta>0 .
$$
Here the left-hand side includes multiplicities. Thus $D$ is nonempty,
and it is proper since $s|_{\widetilde Z}$ is nonzero somewhere.
\end{proof}

\subsection*{The cone condition}\label{sec:algebra}
Set $q_r=c_{n-r}/\binom nr$ for $1\le r<n$ and $q_n=0$. For a positive form $A$ and a semipositive form $G$ on a $j$-dimensional complex vector space, put
$$
 \begin{aligned}
 Q_j(A,G)&=\sum_{r=1}^j q_r\sigma_r(A^{-1}G),\qquad Q_0=0,\\
 P_j(A,G)&= A^j-\sum_{r=1}^j\binom jr q_r G^r\wedge A^{j-r}.
 \end{aligned}
$$
Write $\mu_1,\ldots,\mu_j$ for the eigenvalues of $G$ with respect to $A$. In an $A$-unitary eigenbasis, write $e_i=\ii\,dz^i\wedge d\bar z^i$. Since $e_i^2=0$ and the $e_i$ commute,
$$
 \begin{aligned}
 A^j&=j!\, e_1\wedge\cdots\wedge e_j,\\
 G^r\wedge A^{j-r}
   &=r!(j-r)!\sum_{|I|=r}\Big(\prod_{i\in I}\mu_i\Big)
                  e_1\wedge\cdots\wedge e_j .
 \end{aligned}
$$
It follows that $P_j(A,G)=(1-Q_j(A,G))A^j$. For $m=n-p$ and $k=n-r$,
$$
 \binom np\binom mr\frac{1}{\binom nr}
 =\frac{(n-r)!}{p!(n-r-p)!}=\binom kp.
$$
Thus \eqref{eq:numerical} is equivalently $\int_{V_{\rm reg}}P_m(\omega_0,\chi)\wedge\eta>0$.
For transverse complex dimension three, the equation \eqref{eq:main} is
$$
 \Omega^3=c_2\chi\wedge\Omega^2+c_1\chi^2\wedge\Omega+f\chi^3.
$$
The numerical tests~\eqref{eq:numerical} become
$$
 \begin{aligned}
 \int_{V_{\rm reg}}(3\omega_0^2-2c_2\chi\wedge\omega_0-c_1\chi^2)\wedge\eta&>0
   &&(\dim^T_\CC V=2),\\
 \int_{C_{\rm reg}}(3\omega_0-c_2\chi)\wedge\eta&>0
   &&(\dim^T_\CC C=1).
 \end{aligned}
$$
For example, on a coordinate two-plane with $\chi=I$ and $\Omega$
having eigenvalues $\lambda_i,\lambda_j$, the pointwise surface test is
$3\lambda_i\lambda_j-c_2(\lambda_i+\lambda_j)-c_1>0$.
This explains the polynomials $P_j$ appearing in the induction.

The following lemma is the tranverse version of \cite[Lemma 3.2]{DP}.

\begin{lem}\label{lem:planes}
A transverse K\"ahler form $A$ satisfies \eqref{eq:cone} precisely when $Q_{n-1}(A|_H,\chi|_H)<1$ on every complex hyperplane $H$. A smooth strict representative on a compact manifold satisfies
$$
 P_j(A|_W,\chi|_W)\geq\epsilon (A|_W)^j
 \qquad (1\leq j<n)
$$
with a common $\epsilon>0$ on all transverse complex $j$-planes $W$.
\end{lem}
\begin{proof}
On a hyperplane the left side of \eqref{eq:cone}, divided by $n$, restricts to $P_{n-1}(A|_H,\chi|_H)$ since $\binom{n-1}{r}/\binom nr=(n-r)/n$. A real $(n-1,n-1)$-form is strictly positive precisely when it gives a positive volume on each complex hyperplane. Order the eigenvalues of $A^{-1}\chi$ as $\mu_1\geq\cdots\geq\mu_n$. If $\nu_1\geq\cdots\geq\nu_j$ are the eigenvalues on $W$, the variational characterization gives
$$
 \nu_i=\max_{\substack{L\subset W\\\dim L=i}}\
        \min_{0\ne v\in L}\frac{\chi(v,\bar v)}{A(v,\bar v)}
 \leq\max_{\substack{L\subset\CC^n\\\dim L=i}}\
        \min_{0\ne v\in L}\frac{\chi(v,\bar v)}{A(v,\bar v)}
 =\mu_i .
$$
Every coefficient $q_r$ is nonnegative. Consequently the largest value on $j$-planes is attained on the span of the first $j$ eigenvectors and is bounded by the value on the first $n-1$. The maximum over the compact hyperplane bundle is $1-\epsilon<1$. Multiply by $(A|_W)^j$ to obtain the assertion.
\end{proof}
In particular a strict representative $A\in[\omega_0]_B$ gives the quantitative necessity of the numerical tests, since
$$
 \int_{V_{\rm reg}}P_m(\omega_0,\chi)\wedge\eta
 =\int_{V_{\rm reg}}P_m(A,\chi)\wedge\eta
 \geq\epsilon\int_{V_{\rm reg}}\omega_0^m\wedge\eta>0 .
$$

\subsection*{Convexity and the dependence on the background}
We use the following properties of $Q_j$ to obtain~\eqref{eq:buffer} and to preserve the strict cone inequality during the smoothing and gluing in Lemma~\ref{lem:glue}.

For a fixed $G\geq0$, the map $A\mapsto Q_j(A,G)$ on a fixed plane is decreasing in the order of positive forms and is convex. The first assertion follows by applying the variational formula to $G(v,\bar v)/A(v,\bar v)$. To verify convexity take $G>0$, choose a $G$-unitary basis, and write $g_r(\lambda)=\sigma_r(\lambda_1^{-1},\ldots,\lambda_j^{-1})$. For $m_I(\lambda)=\prod_{i\in I}\lambda_i^{-1}$ one has
$$
 D^2 m_I(\lambda)[x,x]=m_I(\lambda)
 \left[\left(\sum_{i\in I}\frac{x_i}{\lambda_i}\right)^2+
             \sum_{i\in I}\frac{x_i^2}{\lambda_i^2}\right]\geq0 .
$$
Thus $g_r=\sum_{|I|=r}m_I$ is convex and symmetric. If $D$ is a positive Hermitian matrix, its diagonal in any orthonormal basis is a doubly stochastic average of the permutations of its eigenvalue vector. 

That is, if we take $\lambda=(\lambda_1,\ldots,\lambda_j)$ be the eigenvalue vector of a positive Hermitian matrix $D$, then in any orthonormal basis, the
vector of diagonal entries $(D_{11},\ldots,D_{jj})$ is a weighted average of permutations of $\lambda$, with nonnegative weights that sum to one.

Indeed, $D=U\operatorname{diag}(\lambda)U^*$ gives $D_{ii}=\sum_a|U_{ia}|^2\lambda_a$, and every doubly stochastic matrix is a convex combination of permutation matrices. Hence $g_r(\operatorname{diag}D)\leq g_r(\lambda(D))$. Diagonalizing $(1-s)A+sB$ in the same basis in both summands gives
$$
 \begin{aligned}
 g_r(\lambda((1-s)A+sB))
 &\leq(1-s)g_r(\operatorname{diag}A)+s g_r(\operatorname{diag}B)\\
 &\leq(1-s)g_r(\lambda(A))+s g_r(\lambda(B)).
 \end{aligned}
$$
Sum with weights $q_r$ and pass from $G+\epsilon I$ to $G$ for a semipositive background. Intersections of these constraints over all $j$-planes are therefore convex and are preserved on adding a positive semidefinite form.

Here is the estimate used when the background varies in a coordinate chart. If $A\geq bI$, $0\leq G,G'\leq CI$ and $\|G-G'\|\leq h$, the eigenvalues of $A^{-1/2}GA^{-1/2}$ and $A^{-1/2}G'A^{-1/2}$ lie in $[0,C/b]$ and differ, in the same order, by at most $h/b$. Expanding each product in $\sigma_r$ by telescoping yields
\begin{equation}\label{eq:background-error}
 |Q_j(A,G')-Q_j(A,G)|
 \leq \frac{h}{b}\sum_{r=1}^j q_r\binom jr r(C/b)^{r-1}.
\end{equation}
Restriction to a plane preserves the hypotheses, so the constant is independent of that plane.

\subsection*{The cone condition for positive solutions}
Under the hypotheses of Theorem~\ref{thm:pde}, every positive solution satisfies the strict cone condition. The estimate~\eqref{eq:branch-bound} used to prove this also gives ellipticity along the continuity path
in Section~\ref{sec:pde}.

Here $A=\chi^{-1}\Omega$ denotes the endomorphism corresponding to a positive form. For the coefficients $tc_k$, $0<t\leq1$, put $a_i=\lambda_i^{-1}$ where $\lambda_i$ are the eigenvalues of $A$. Write $a_I=\prod_{j\in I}a_j$ and use a subscript $;i$ on $\sigma_r$ to omit $a_i$. The mixed terms containing $a_i$ have sum
$$
 L_i=t\sum_{r=1}^{n-1}q_r\sum_{\substack{|I|=r\\i\in I}}a_I ,
 \qquad Q_{;i}=t\sum_{r=1}^{n-1}q_r\sigma_{r;i}(a).
$$
Thus $Q_{;i}\leq1$ for every $i$ describes the closed hyperplane inequalities in the positive cone. The eigenvalue form of the equation with last coefficient $h$ is $1=Q_{;i}+L_i+h/\det A$.

The following is a transverse version of \cite[Lemma~2.1]{DP}. We also record the pointwise estimate for the scaled coefficients $tc_k$.
\begin{lem}\label{lem:branch}
Suppose some $c_k>0$, put $\zeta=\max\{k:c_k>0\}$ and $r=n-\zeta$. On the closed hyperplane cone one has
\begin{equation}\label{eq:branch-bound}
 L_i\det A\ \geq\ b_t:=
 \frac{t c_\zeta r}{n}
 \left(\frac{t c_\zeta\zeta}{n}\right)^{\zeta/r}
 \qquad(1\leq i\leq n).
\end{equation}
In particular every positive solution of \eqref{eq:main} under the hypotheses of Theorem~\ref{thm:pde} satisfies \eqref{eq:cone}.
\end{lem}
\begin{proof}
Set $P=\prod_{j\ne i}\lambda_j$ and $s=t c_\zeta/\binom nr$. The arithmetic--geometric mean of the $r$-fold products in the $n-1$ numbers $a_j$ with $j\ne i$ gives
$$
 1\geq s\sigma_{r;i}(a)\geq s\binom{n-1}{r} P^{-r/(n-1)} .
$$
Taking complements of the $r$-element sets which contain $i$, and applying the same inequality to the $\lambda_j$, gives
$$
 L_i\det A\geq s\,\sigma_{\zeta}(\lambda_1,\ldots,\widehat{\lambda_i},\ldots,\lambda_n)
 \geq s\binom{n-1}{\zeta}P^{\zeta/(n-1)} .
$$
Substitution of the first lower bound for $P$ in the second gives \eqref{eq:branch-bound}.

For the last assertion take $t=1$ and $h=f$. On the compact homologically orientable transversely K\"ahler manifold with characteristic form $\tau$, the condition $\int_M f\chi^n\wedge\tau\geq0$ implies that some point has $f\geq0$. At that point $1-Q_{;i}=L_i+f/\det A>0$ for all $i$. If the cone condition failed elsewhere, connectedness and continuity of the largest hyperplane value would give a first point with $\max_i Q_{;i}=1$. At this point \eqref{eq:branch-bound} implies $-f=L_i\det A\geq b_1$ for an index attaining equality. But the first entry of the minimum in \eqref{eq:pde-threshold} is $b_{1/2}/(16n)<b_1$. This contradicts $f>-d_{\rm DP}$. When all mixed coefficients vanish, every positive form already satisfies \eqref{eq:cone}.
\end{proof}

\section{The Solution under the Cone Condition}\label{sec:pde}

Throughout this section $(M,\mathcal F,\tau)$ is a compact connected,
 homologically orientable transversely K\"ahler foliation as
in Theorem~\ref{thm:pde}. Its transverse complex dimension is $n$;
$\tau$ is the characteristic form of a taut bundle-like metric and
$\chi,\omega_0$ are transverse K\"ahler forms. We set
$$
 V_\chi=\int_M\chi^n\wedge\tau,\qquad
 C_0=V_\chi^{-1}\int_M\omega_0^n\wedge\tau.
$$
The normalization is
$$
 \int_M\omega_0^n\wedge\tau
 =\sum_{k=1}^{n-1}c_k\int_M\chi^{n-k}\wedge\omega_0^k\wedge\tau
       +\int_M f\chi^n\wedge\tau .
$$
When some $c_k>0$, let $\zeta=\max\{k:c_k>0\}$ and fix $0<K<1$. The lower bound for $f$ similar to the one in \cite[(1.2)]{DP} is $f>-d_{\rm DP}$, where
\begin{equation}\label{eq:pde-threshold}
\begin{split}
d_{\rm DP}=\min\bigg\{&
 \frac{1}{16n}\left(\frac{\zeta c_\zeta}{2n}\right)^{\!\zeta/(n-\zeta)}
     \frac{c_\zeta(n-\zeta)}{2n},\quad
 \frac{\zeta c_\zeta^2}{4n},\quad
 \frac{c_\zeta^{\,n/(n-\zeta)}}{4n},\quad
 \frac{C_0}{4},\\[-2pt]
 &\frac{K}{2n}
 \left(\frac{c_\zeta}{2\binom n\zeta}\right)^{\!n/(n-\zeta)}
 \bigg\}.
\end{split}
\end{equation}
Indeed, the matrix which specifies $K$ in that paper has diagonal entries $\binom{n-1}{\zeta}$ and off-diagonal entries $\binom{n-2}{\zeta}$. Its smallest eigenvalue is $\binom{n-2}{\zeta-1}\geq1$.

We follow the continuity method of Datar--Pingali~\cite[Theorem~2.1]{DP} to prove the equivalence between the existence of solution and the cone condition. Lemma~\ref{lem:branch} gives the necessity of the cone condition, and its estimate~\eqref{eq:branch-bound} controls the negative term in the linearization along the continuity path. For existence, we use the transverse Calabi--Yau theorem~\cite{EK} to start the path and basic elliptic theory to prove openness. 

For the oscillation bound, Datar--Pingali~\cite[Section~2]{DP}, used the Moser iteration. For this step,
we use the Aleksandrov--Bakelman--Pucci maximum principle
\cite[Lemma~9.2]{GT} in the contact-set form used by
Sz\'ekelyhidi~\cite[Propositions~10 and~11]{Szekelyhidi}
and, in the transverse setting, by Feng--Zheng~\cite[Theorem~3.1]{FZ}.
On a transverse ball centered at a minimum of the potential, the strict cone condition bounds the Hessian on the contact set. The resulting lower bound for its volume, together with the $L^1$ estimate for the potential, gives the oscillation bound.

\begin{proof}[\bf Proof of Theorem~\ref{thm:pde}]
As (i)$\Longrightarrow$(ii) was proved in
Lemma~\ref{lem:branch}, we define the following continuity path equation to prove (ii)$\Longrightarrow$(i).

We use the volume form $dV=\chi^n\wedge\tau$. If all the $c_k$ vanish, the normalization gives $\int_M f\,dV=\int_M\omega_0^n\wedge\tau$, and the assertion is the transverse Calabi--Yau theorem \cite{EK}. Suppose some $c_k>0$. For $0\le t\le1$ put $h_t=tf+(1-t)C_0$ and seek $\Omega_t=\widehat\Omega+\ddbarb u_t>0$ with
\begin{equation}\label{eq:pde-path}
 \Omega_t^n=t\sum_{k=1}^{n-1}c_k\chi^{n-k}\wedge\Omega_t^k+h_t\chi^n .
\end{equation}
The integral of the right-hand side equals $\int_M\omega_0^n\wedge\tau$ for every $t$. The transverse Calabi--Yau theorem solves the equation at $t=0$. The subsolution $\widehat\Omega$ satisfies the hyperplane inequalities for all $tc_k$ with the same strict margin. We prove estimates uniform in $t$ for solutions on this branch.

\textbf{\emph{Openness:} }
Let $Q_t=n\Omega_t^{n-1}-t\sum_k kc_k\chi^{n-k}\wedge\Omega_t^{k-1}$. The differential in the potential of the left-hand side minus the right-hand side of \eqref{eq:pde-path}, divided by $\chi^n$, is $\mathcal L_t v=Q_t\wedge\ddbarb v/\chi^n$. For real basic functions $v,w$, Stokes' formula gives
$$
 -\int_M w\mathcal L_t v\,dV
 =\operatorname{Re}\int_M\tau\wedge\ii\db v\wedge\dbarb w\wedge Q_t .
$$
The expression is symmetric in $v,w$ and strictly positive for
$v=w$ unless $v$ is constant. The operator $-\mathcal L_t$ is basic,
transversely elliptic and formally self-adjoint. Its kernel is the
constants by the maximum principle. The Fredholm and Schauder theory
for basic transversely elliptic operators~\cite{EK} therefore gives
$$
 -\mathcal L_t:\{v\in C_B^{k+2,\alpha}:\int_Mv\,dV=0\}
 \longrightarrow
 \{h\in C_B^{k,\alpha}:\int_Mh\,dV=0\}
$$
as an isomorphism. The nonlinear map takes values of mean zero
by the integral normalization. The implicit function theorem
proves openness. This argument uses no global Reeb vector field
and works for arbitrary-dimensional taut foliations.

\textbf{\emph{The oscillation:}}
Normalize $\sup_M u_t=0$. Let $g_\chi$ be the bundle-like metric obtained from the chosen taut metric by keeping its leafwise metric and horizontal distribution and replacing its transverse metric by $g_\chi^T$. Its characteristic $k$-form is still $\tau$, so Rummler's formula implies that the leaves remain minimal. Thus, on basic functions, the Riemannian Laplacian of $g_\chi$ agrees with the transverse Riemannian Laplacian. Taking the transverse trace of $\ddbarb u_t\geq-\widehat\Omega$ gives $\Delta_{g_\chi}u_t\geq-C$. The Green representation at a maximum, using the Green kernel of $-\Delta_{g_\chi}$ shifted to be nonnegative, gives
$$
 0-\frac{1}{\int_M dV}\int_Mu_t\,dV\le C,
 \qquad \int_M |u_t|\,dV\le C .
$$
Take a transverse ball $|z|<r$ centered at a minimum point, with $r>0$ fixed uniformly by compactness. Put $m=\inf_Mu_t$, $w(z)=u_t(z)+e|z|^2$, with $e>0$ small. For each $p\in\RR^{2n}$ with $|p|<er/2$, the minimum of $w-p\cdot z$ lies in the interior, since on $|z|=r$ its value is at least $m+er^2/2$. On the set $E$ of such contact points,
$$
 D^2w\ge0,\qquad w\le m+er^2/2,\qquad
 |B_{er/2}^{2n}|\le\int_E\det_{\RR}D^2w\,dz .
$$
The last inequality is the area formula for $Dw$. On $E$ one has $\Omega_t\ge B:=\widehat\Omega-e\ddbar|z|^2$. Choose $e$ uniformly so that $B\ge b\chi$ and all its hyperplane tests are at most $1-\delta$, with $b,\delta>0$.

Let $\la_1\le\cdots\le\la_n$ be the eigenvalues of $A=\chi^{-1}\Omega_t$ and $a_i=1/\la_i$. In a $\chi$-unitary eigenframe, \eqref{eq:pde-path} is
\begin{equation}\label{eq:pde-inverse}
 F(A)=t\sum_{r=1}^{n-1}q_r\sigma_r(a)+h_t(x)\prod_{i=1}^n a_i=1 .
\end{equation}
In this expression and below the suppressed parameters of $F$ are $t$ and $x$. Separate the monomials into those containing $a_n$ and those omitting it. The sum of the latter terms on $E$ is at most $1-\delta$ by the min--max principle and $\Omega_t\ge B$. Every $a_i\le1/b$ on $E$, so
$$
 1\le1-\delta+C/\la_n,\qquad
 \la_n\le C/\delta,\qquad
 0\le\operatorname{tr}_{\RR}D^2w\le C \quad\hbox{on }E .
$$
Thus $0\le\det_{\RR}D^2w\le(\operatorname{tr}_{\RR}D^2w/(2n))^{2n}\le C$ on $E$, which yields $|E|\ge c>0$. The transverse coordinate balls extend to foliated charts whose plaques have uniformly positive leafwise volume. Basicness and comparability of the volume densities give $\int_{|z|<r}|u_t|\,dz\le C$. Hence
$$
 |E|\,(-m-er^2/2)\le\int_E|u_t|\,dz\le C .
$$
This is the desired uniform oscillation bound.

\textbf{\emph{Derivatives of the operator:}}
We record the matrix calculations for the trace estimate. They also explain the use of the lower bound on $f$. For a nonempty proper subset $J\subset\{1,\ldots,n\}$ put $w_J=tq_{|J|}\prod_{j\in J}a_j$ and put $w_{\{1,\ldots,n\}}=h_t\prod_j a_j$. With $D=\prod_i\la_i$, define
$$
 L_i=\sum_{J\ni i,\ |J|<n} w_J,\quad
 U_i=\sum_{J\ni i}w_J=L_i+h_t/D,\quad
 d_i=-\frac{\d F}{\d\la_i}=U_i/\la_i .
$$
Here and below the cone for $t$ is defined by $\sum_{J\not\ni i}w_J<1$ for all $i$ in an eigenframe, or equivalently by the hyperplane inequalities. When $t\le1/2$, $h_t\ge3C_0/8>0$. When $t\ge1/2$, \eqref{eq:branch-bound} gives $L_iD\ge b_t\ge b_{1/2}>0$, and the first term in \eqref{eq:pde-threshold} is $b_{1/2}/(16n)$. Thus throughout the cone
$$
 h_t<0\quad\Longrightarrow\quad |h_t|/D\le L_i/(16n).
$$
Consequently $d_i>0$ throughout the cone for each $t$. On the level \eqref{eq:pde-inverse} we have the sharper identities and bounds
\begin{equation}\label{eq:pde-weights}
 U_i=1-\sum_{J\not\ni i}w_J,\qquad
 0<U_i\le1,\qquad \sum_i\la_i d_i\le n,\qquad
 t/D\le C U_i .
\end{equation}
The last inequality follows from $U_i\ge h_t/D$ for $t\le1/2$ and $U_i\ge(1-1/(16n))L_i$ for $t\ge1/2$. In particular $t/D\le C$ on the level set.

For a complex matrix $H$, write $Z_i=H_{i\bar i}/\la_i$. The second derivative of a smooth spectral function in the directions $H,H^*$ is the sum of its eigenvalue Hessian on the diagonal and its divided differences on the off-diagonal entries. For the monomials in \eqref{eq:pde-inverse} this reads
$$
 \begin{aligned}
 F''[H,H^*]={}&\sum_J w_J\left|\sum_{i\in J}Z_i\right|^2
          +\sum_i U_i|Z_i|^2\\
 &+\sum_{i\ne j}
 \frac{F_i-F_j}{\la_i-\la_j}|H_{i\bar j}|^2 ,
 \qquad F_i=\frac{\d F}{\d\la_i}.
 \end{aligned}
$$
Indeed for a Hermitian variation $H$ and simple eigenvalues, differentiating $(A+sH)e_i(s)=\la_i(s)e_i(s)$ gives
$$
 \la_i'(0)=H_{i\bar i},\qquad
 \la_i''(0)=2\sum_{j\ne i}\frac{|H_{i\bar j}|^2}{\la_i-\la_j}.
$$
For a monomial $w_J$, the diagonal part of its second derivative is
$w_J[(\sum_{i\in J} Z_i)^2+\sum_{i\in J}Z_i^2]$.
Combining the terms with indices $(i,j)$ and $(j,i)$ gives the divided differences displayed above. Polarization gives the formula for complex $H$, and a limit gives it at repeated eigenvalues. For $i\ne j$, set $W=\sum_{J\ni i,j}w_J$. By symmetry the weights of the terms containing only $i$, respectively only $j$, among these two indices are $a_i C_{ij}$, respectively $a_j C_{ij}$, where $C_{ij}\ge0$. Thus $U_i=W+a_iC_{ij}$ and
$$
 \frac{F_i-F_j}{\la_i-\la_j}
 =a_i a_j\bigl(W+(a_i+a_j)C_{ij}\bigr)\ge d_i/\la_j .
$$
The only possible negative term in the first sum of the Hessian comes from the full set. Its absolute value is bounded by $n|h_t|D^{-1}\sum_i|Z_i|^2$ when $h_t<0$. The bound on $|h_t|/D$ gives $n|h_t|/D\le U_i/2$ for every $i$. We have proved on the whole cone that
\begin{equation}\label{eq:pde-hessian}
 F''[H,H^*]\ge
 \sum_{i\ne j}\frac{d_i}{\la_j}|H_{i\bar j}|^2
 +\frac12\sum_i\frac{d_i}{\la_i}|H_{i\bar i}|^2 .
\end{equation}
In particular $F$ is convex. By Lemma~\ref{lem:planes}, a positive form $A$ belongs to the cone
at time $t$ precisely when $tQ_{n-1}(A|_H,\chi|_H)<1$ for every
complex hyperplane $H$. For each $H$, the left-hand side is convex
in $A$, so every convex combination of two forms in the cone
satisfies the same inequalities.

\textbf{\emph{The subsolution inequality :} }
Choose $s,\varepsilon>0$ so that $B=\widehat\Omega-s\chi>0$ satisfies all the hyperplane inequalities with bound $1-2\varepsilon$. Work in a $\chi$-unitary frame. For a unit vector $e$, put $B_N=B+Nee^*$ and split $e^\perp\oplus\CC e$. If the blocks of $B$ are $B',v,v^*,b$, then
$$
 B_N^{-1}
 =\begin{pmatrix}(B')^{-1}&0\\0&0\end{pmatrix}
 +\frac{1}{N+b-v^*(B')^{-1}v}
 \begin{pmatrix}(B')^{-1}v\\-1\end{pmatrix}
 \begin{pmatrix}v^*(B')^{-1}&-1\end{pmatrix}.
$$
The error is $O(N^{-1})$ uniformly in $x,t,e$. Substituting in the inverse polynomial gives $F(B_N)\le1-2\varepsilon+O(N^{-1})$. Fix $N$ so large that $F(B_N)\le1-\varepsilon$. Now choose $e$ to be a largest eigenvector of $A$. Both $A$ and $B_N$ lie in the convex cone. By the tangent plane inequality for $F$,
$$
 F(B_N)\ge F(A)-\sum_i d_i\bigl(\widehat\Omega_{i\bar i}-s+N\delta_{in}-\la_i\bigr).
$$
Since $d_n\le1/\la_n$ by \eqref{eq:pde-weights}, we obtain
\begin{equation}\label{eq:pde-subsol}
 \sum_i d_i(\widehat\Omega_{i\bar i}-\la_i)
 \ge\varepsilon/2+s\sum_i d_i\qquad
 \hbox{if }\la_n\ge2N/\varepsilon .
\end{equation}

\textbf{\emph{The trace estimate:}}
Let $P$ be a maximum of $\log\la_n-L_0u_t$, where $L_0>0$ will be fixed below. Choose transverse holomorphic normal coordinates for $\chi$ near $P$ in which $\Omega=\Omega_t$ is diagonal at $P$, and extend its last coordinate vector as $\d/\d z^n$. The scalar function
$$
 G=\log(\Omega_{n\bar n}/\chi_{n\bar n})-L_0u_t
$$
also has a local maximum at $P$ because the Rayleigh quotient is bounded above by $\la_n$ with equality at $P$. This works for a multiple largest eigenvalue. At $P$ write $H_{i\bar j}=\d_n\Omega_{i\bar j}$ and $L=\sum_i d_i\d_i\dbar_i$, with $\d_i=\d/\d z^i$ and $\dbar_i=\d/\d\bar z^i$. All formulas below are at $P$. With $A$ held fixed, differentiation in the point variable gives $F_{,n\bar n}=t f_{n\bar n}/D$ and $F_{i,n}=-t f_n/(D\la_i)$. From \eqref{eq:pde-weights} and Young's inequality,
$$
 |F_{,n\bar n}|\le C,\quad |F_{i,n}|\le C d_i,\quad
 \left|2\operatorname{Re}\sum_i F_{i,n}\overline{H_{i\bar i}}\right|
 \le\frac12\sum_i\frac{d_i}{\la_i}|H_{i\bar i}|^2+C\sum_i\la_i d_i .
$$
Differentiate \eqref{eq:pde-inverse} in $z^n,\bar z^n$. The first derivatives of $\chi$ vanish. The second derivative of $\chi^{-1}$ contributes terms bounded by $C\sum_i\la_id_i$, since $\Omega$ is diagonal at $P$. The closedness of $\Omega$ gives $\d_n\dbar_n\Omega_{i\bar i}=\d_i\dbar_i\Omega_{n\bar n}$. We obtain
$$
 \begin{aligned}
 L\Omega_{n\bar n}
 &=F''[H,H^*]+2\operatorname{Re}\sum_i F_{i,n}\overline{H_{i\bar i}}
    +F_{,n\bar n}+O\left(\sum_i\la_i d_i\right)\\
 &\ge\sum_{i\ne j}\frac{d_i}{\la_j}|H_{i\bar j}|^2-C ,
 \end{aligned}
$$
where the last step uses \eqref{eq:pde-hessian}. Differentiating $G$ once and twice, and using $|L\log\chi_{n\bar n}|\le C\sum_i d_i$, gives
$$
 \frac{\d_i\Omega_{n\bar n}}{\la_n}=L_0\d_i u_t,\qquad
 0\ge LG\ge
 \frac{L\Omega_{n\bar n}}{\la_n}
 -\sum_i d_i\frac{|\d_i\Omega_{n\bar n}|^2}{\la_n^2}
 -C\sum_i d_i+L_0\sum_i d_i(\widehat\Omega_{i\bar i}-\la_i).
$$
For each $i\ne n$ the positive term with $j=n$ cancels the corresponding negative square, since $H_{i\bar n}=\d_i\Omega_{n\bar n}$. Suppose $\la_n\ge2N/\varepsilon$ and use \eqref{eq:pde-subsol} for the last sum. The surviving square is at most $d_n L_0^2|\d_nu_t|^2\le L_0^2|\d_nu_t|^2/\la_n$. Thus
$$
 0\ge L_0\varepsilon/2+(L_0s-C)\sum_i d_i
             -\frac{C+L_0^2|\d_nu_t|^2}{\la_n} .
$$
Fix $L_0$ with $L_0s\ge C$. This bounds $\la_n(P)$ by $C(1+\sup_M|\nabla^T u_t|^2_\chi)$. For every $x$, maximality gives $$\la_n(x)\le e^{L_0 \operatorname{osc}_M u_t}\la_n(P).$$ The case $\la_n(P)<2N/\varepsilon$ is covered by the same uniform estimate. We conclude
\begin{equation}\label{eq:pde-gradient-trace}
 \sup_M\operatorname{tr}_\chi\Omega_t
 \le C\bigl(1+\sup_M|\nabla^T u_t|^2_\chi\bigr).
\end{equation}

\textbf{\emph{The gradient and higher derivatives:}}
Suppose $M_j=\sup_M|\nabla^T u_{t_j}|_\chi\to\infty$, and choose $x_j\in M$ where this maximum is attained. By compactness, after passing to a subsequence, $x_j\to x\in M$. Fix a foliated coordinate chart about $x$, and let $z_j$ denote the transverse coordinate of $x_j$. For some $c>0$ and all sufficiently large $j$, the ball
$B(z_j,c)$ lies in the transverse coordinate domain. Set
$$
v_j(z)=u_{t_j}(z_j+z/M_j),\qquad |z|<cM_j.
$$
The oscillation bound and normalization give $|v_j|\le C$. The first derivatives are bounded, and $|Dv_j(0)|\ge c'>0$ by equivalence of the Euclidean and transverse metrics. Positivity and \eqref{eq:pde-gradient-trace} give
$$
 -CM_j^{-2} I\le((v_j)_{k\bar l})\le C(1+M_j^{-2}) I ,
 \qquad |\Delta_{\RR^{2n}}v_j|\le C .
$$
The interior $W^{2,p}$ estimate for the Euclidean Laplacian on fixed balls, with $p>2n$, gives a subsequence converging in $C^1_{\mathrm{loc}}$ to $v$. Then $v$ is bounded and plurisubharmonic on $\CC^n$, while $|Dv(0)|\ge c'$. On each complex line, Liouville's theorem for bounded-above subharmonic functions makes $v$ constant. This contradiction bounds $|\nabla^Tu_t|$, and \eqref{eq:pde-gradient-trace} now gives $\la_n\le C$.

For $t\le1/2$, \eqref{eq:pde-path} gives $D\ge h_t\ge3C_0/8$ and consequently $\la_1\ge(3C_0/8)\la_n^{1-n}$. For $t\ge1/2$, let $r=n-\zeta$, and choose a set of $r$ indices containing $1$. Some hyperplane omits an index outside this set, since $r<n$. Its cone inequality gives
$$
 1\ge t q_r\prod_{j=1}^{r}\la_j^{-1}
 \ge\frac{q_r}{2\la_1 C^{r-1}},\qquad \la_1\ge q_r/(2C^{r-1}) .
$$
Thus $bI\le A\le BI$ for fixed $0<b<B$. The cone has a uniform margin along the solutions. Indeed \eqref{eq:pde-weights} gives $1-\sum_{J\not\ni i}w_J=U_i$, while
$$
 U_i\ge
 \begin{cases}
 (3C_0/8)B^{-n}, &t\le1/2,\\
 (1-1/(16n)) b_{1/2} B^{-n}, &t\ge1/2 .
 \end{cases}
$$
In the second line use $U_i\ge(1-1/(16n))L_i$, valid also when $h_t\ge0$. This gives $0<\kappa\le d_i\le K'$ on the solutions, and excludes limits on the boundary of the cone.

For clarity we describe the local application of Evans--Krylov. Write $\widehat\Omega=\ddbar p$ on a transverse ball and let $H=((u_t+p)_{i\bar j})$. Fix its center $x_0$. Take the compact convex set of positive matrices between fixed scalar bounds (chosen to contain the solution matrices) whose hyperplane tests relative to $\chi(x_0)$ are at most $1-\delta/2$, where $\delta$ is the uniform cone margin above. On these bounded matrix intervals the tests change by at most $C|\chi(x)-\chi(x_0)|$. Hence, by reducing the radius uniformly, every solution matrix on the ball belongs to this set, and every matrix of the set belongs to the cone at every point of the ball. On this set $H\mapsto-F(\chi(x)^{-1}H)$ is concave by \eqref{eq:pde-hessian}. The lower bounds for $U_i$ above used only the bounds for the determinant and membership in the cone, so ellipticity is uniform there as well. The coefficients have uniform derivatives in $x$. The interior Evans--Krylov estimate for the complex part of the Hessian \cite[Theorem~1.2]{TWWY} gives $\|u_t\|_{C^{2,\alpha}}\le C$ on smaller transverse balls. Schauder estimates for the differentiated equation give $\|u_t\|_{C^k}\le C_k$ for each $k$. A finite cover gives a smooth convergent subsequence along every convergent sequence of solvable parameters. Its limit is basic and satisfies \eqref{eq:pde-path} with the strict cone condition. This proves closedness and gives existence at $t=1$.

\textbf{\emph{Uniqueness:}}
For two admissible solutions take $\Omega_s=\Omega_0'+s\ddbarb v$ along the segment between them. Convexity of the cone gives $Q_s=n\Omega_s^{n-1}-\sum_k kc_k\chi^{n-k}\wedge\Omega_s^{k-1}>0$. The difference of the equations and basic integration by parts give
$$
 \ddbarb v\wedge\int_0^1Q_s\,ds=0,\qquad
 \int_M\tau\wedge\ii\db v\wedge\dbarb v\wedge\int_0^1Q_s\,ds=0 .
$$
It follows that $\db v=0$ and $v$ is constant.
\end{proof}

\begin{rem}
Only the basic Stokes formula, transverse K\"ahler geometry and
the standard transverse elliptic theory are used in the proof.
For the smooth resolved subvariety $\widetilde Z$ in
Lemma~\ref{lem:ind-forcing} the characteristic form is
$\tau=\hat\eta|_{\widetilde Z}$ and the reference transverse
K\"ahler form is $\ka|_{\widetilde Z}$. Their construction and
homological orientability are established in Section~\ref{sec:blow up}
and Lemma~\ref{lem:ind-positive-divisor}.
\end{rem}

\section{Mass Concentration on a Foliated Divisor}\label{sec:mass}

Let $(M,\sF_\xi)$ be a compact connected homologically orientable
transversely K\"ahler manifold of transverse complex dimension $d$, with
invariant characteristic form $\tau$, and let $\theta$ be a transverse
K\"ahler form. All integrations in this section use $\tau$.
We first give a measure estimate that applies both to the original Sasaki
manifold and to a resolution of a proper foliated analytic subset. It gives the divisorial concentration used in \cite{DemPaun,DP,Ballal}.

\begin{lem}\label{lem:transfer}
Let $(M,\sF_\xi,\tau)$ be as above, and let $H_j,R_j$ be transverse
K\"ahler forms with bounded basic classes. Suppose that $a,b>0$ are independent of $j$ and that
$$
 R_j\geq a\theta,\qquad H_j^d\geq bR_j^d,\qquad
 R_j\rightharpoonup R\geq\delta[D]
$$
for some $\delta>0$ and some nonempty effective foliated divisor $D$. Every weak limit $H$ of the $H_j$ satisfies $H\geq\gamma[D]$ for some $\gamma>0$.
\end{lem}
\begin{proof}
For a transverse positive form $A$, write $d\mu_A=A\wedge\theta^{d-1}\wedge\tau$ and $dV_\theta=\theta^d\wedge\tau$. The same notation defines the trace measure of a positive current. Pass to a subsequence with $H_j\rightharpoonup H$. At a point set $x=\operatorname{tr}_\theta H_j$, $y=\operatorname{tr}_\theta R_j$ and $z=\operatorname{tr}_{H_j}R_j$. Since $H_j\leq x\theta$ we have $H_j^{-1}\geq x^{-1}\theta^{-1}$ and therefore $xz\geq y$. In terms of densities,
$$
 \frac{d\mu_{H_j}}{dV_\theta}=\frac{x}{d},\qquad
 \frac{d\mu_{R_j}}{dV_\theta}=\frac{y}{d},\qquad
 \frac{R_j\wedge H_j^{d-1}\wedge\tau}{dV_\theta}
   =\frac{z}{d}\,\frac{H_j^d}{\theta^d}.
$$
Write $\lambda_i$ for the $\theta$-eigenvalues of $R_j$. Since $\lambda_k\geq a$ for every $k$, $\prod_k\lambda_k\geq a^{d-1}\lambda_i$ for every $i$. Averaging in $i$ gives
$$
 \frac{H_j^d}{\theta^d}\geq b\prod_k\lambda_k
 \geq ba^{d-1}\frac{y}{d}.
$$
Multiplication of the density identities and use of $xz\geq y$ now give
$$
 \left(\frac{d\mu_{R_j}}{dV_\theta}\right)^2
 \leq\frac{d}{ba^{d-1}}\frac{d\mu_{H_j}}{dV_\theta}\,
       \frac{R_j\wedge H_j^{d-1}\wedge\tau}{dV_\theta}.
$$
For any continuous $0\leq u\leq1$, multiply the square root by $u$, integrate and apply Cauchy--Schwarz. This gives
\begin{equation}\label{eq:mass-cs}
 \left(\int u\,d\mu_{R_j}\right)^2
 \leq\frac{d}{ba^{d-1}}\left(\int u\,d\mu_{H_j}\right)
        \int u\,R_j\wedge H_j^{d-1}\wedge\tau
 \leq C\int u\,d\mu_{H_j}.
\end{equation}
Indeed $\int R_j\wedge H_j^{d-1}\wedge\tau$ is a fixed polynomial pairing of the bounded cohomology classes, and is uniformly bounded above.

Write $D=\sum_{i=1}^q m_iD_i$ with $D_i$ distinct and irreducible. For each $i$ choose a compact patch $K_i$ of the regular locus of $D_i$ disjoint from the other components, with $v_i=\mu_{[D_i]}(K_i)>0$. In \eqref{eq:mass-cs} pass to the weak limit for fixed $u$ and then let $u$ decrease to $\mathbf{1}_{K_i}$. For example, use $u_k(x)=\max(0,1-k\operatorname{dist}(x,K_i))$. One obtains
$$
 C\mu_H(K_i)\geq\mu_R(K_i)^2\geq\delta^2m_i^2 v_i^2.
$$
On each transversal the Skoda--El Mir extension theorem makes $\mathbf{1}_{M\setminus D}H$ closed, by extending $H$ from the complement of the analytic divisor. Subtracting it from $H$ gives a positive closed current supported on $D$. The support theorem \cite[Chapter~III]{Demailly} for closed currents of bidegree $(1,1)$ on a hypersurface gives
$$
 H=\mathbf{1}_{M\setminus D}H+\sum_i h_i[D_i],\qquad
 h_i v_i=\mu_H(K_i)\geq\frac{\delta^2m_i^2v_i^2}{C}.
$$
The local coefficients agree on overlapping regular patches because they give the same current there. They therefore agree by continuation on each irreducible component and under transverse coordinate changes. In particular $\gamma=\min_i \delta^2m_i v_i/C>0$ has the required property.
\end{proof}

\subsection*{Regularizing the defining section}
Let $s$ be a basic holomorphic section of $(L,h)$ with divisor $D$, $\ka=c_{1,B}(L,h)$ and $\rho=|s|_h^2$. If $s=g e$ in a basic holomorphic frame with $|e|_h^2=e^{-\phi}$, then $\log\rho=\log|g|^2-\phi$ and
$$
 \nddbarb\log\rho=[D]-\ka,\qquad \ka=\nddbarb\phi .
$$
For $\delta>0$ set
\begin{equation}\label{eq:regdiv}
 R_t=\theta+\delta\nddbarb\log(\rho+t^2).
\end{equation}
Off $D$, differentiate the function $x\mapsto\log(e^x+t^2)$ at $x=\log\rho$. This gives
$$
 \nddbarb\log(\rho+t^2)=
 -\frac{\rho}{\rho+t^2}\ka+
 \frac{t^2\rho}{(\rho+t^2)^2}
  \frac{\ii}{2\pi}\db\log\rho\wedge\dbarb\log\rho .
$$
The last term is semipositive. By smoothness the lower bound extends to $D$. With $\ka\leq K\theta$, $K>0$, one therefore has
$$
 R_t\geq(1-\delta K)\theta,\qquad [R_t]_B=[\theta]_B,\qquad
 R_t\rightharpoonup \theta-\delta\ka+\delta[D].
$$
The last equality follows by differentiating the local $L^1$ limit $\log(\rho+t^2)\downarrow\log\rho$ in distributions.

The mass concentration construction below follows the direct divisor
method of Datar--Pingali~\cite[Theorem~3.1]{DP}, using the transverse
Poincar\'e--Lelong formula from Proposition~\ref{prop:basic-PL}.
Unlike the subsequent construction of a global K\"ahler current, it
requires no positivity assumption on the curvature of $D$. The integral
assumption in the statement is not additional to the generalized
Monge--Amp\`ere problem: it is exactly the normalization
\eqref{eq:normal} with $\int f\chi^n\wedge\tau\geq0$.
In the proof it gives the nonnegative constant $h_t$ needed to apply
Theorem~\ref{thm:pde}; omitting it would not justify that step.

\begin{prop}\label{prop:ambient}
Let $(M,\sF_\xi,\tau)$ be a compact connected homologically orientable
transversely K\"ahler flow of transverse complex dimension $n$.
Let $\chi,\omega_0$ be transverse K\"ahler forms and $c_k\geq0$,
with at least one $c_k>0$. Assume the normalization~\eqref{eq:normal} and
$\int_M f\chi^n\wedge\tau\geq0$, where $f$ is a smooth
basic function, so that
$$
 \int_M P_n(\omega_0,\chi)\wedge\tau
 =\int_M f\chi^n\wedge\tau\geq0.
$$
Suppose $(1+t)[\omega_0]_B$ contains strict cone representatives for all
sufficiently small $t>0$. Let $D$ be a nonempty foliated divisor defined
by a basic holomorphic section of a basic line bundle with a positive
curvature form $\ka$. Then there is a closed positive basic current
$\Theta\in[\omega_0]_B$ satisfying
$$
 \Theta\geq2\beta[D]
$$
for some $\beta>0$. It is a weak limit of smooth transverse K\"ahler
forms satisfying the strict cone condition in the perturbed classes.
\end{prop}
\begin{proof}
Use $\theta=\chi$ in \eqref{eq:regdiv}. Put $V=\int_M\chi^n\wedge\tau$, $I_0=\int_M\omega_0^n\wedge\tau$ and $I_k=\int_M\chi^{n-k}\wedge\omega_0^k\wedge\tau$ for $1\leq k<n$. Prescribe the equation
$$
 \begin{aligned}
 P_n(A_t,\chi)&=R_t^n-\chi^n+h_t\chi^n,\qquad [A_t]_B=(1+t)[\omega_0]_B,\\
 h_tV&=(1+t)^n I_0-\sum_{k=1}^{n-1}c_k(1+t)^k I_k\ .
 \end{aligned}
$$
Its integral is correct since $\int_M R_t^n\wedge\tau=V$. Moreover
$$
 h_t V\geq(1+t)^{n-1}\left(I_0-\sum_{k=1}^{n-1}c_k I_k+tI_0\right)\geq0 .
$$
Only the entry $C_0/4$ in \eqref{eq:pde-threshold} changes with the class. Its value in $(1+t)[\omega_0]_B$ is $(1+t)^n C_0/4\geq C_0/4$. Choose $\delta$ so small that $a=1-\delta K>0$ and $1-a^n<d_{\rm DP}$. The smooth density prescribed on the right then satisfies
$$
 R_t^n/\chi^n-1+h_t\geq a^n-1+h_t>-d_{\rm DP},
 \qquad \int_M (R_t^n-\chi^n+h_t\chi^n)\wedge\tau=h_tV\geq0 .
$$
Theorem~\ref{thm:pde} gives a solution in each class. Notice that
only the upper bound $\ka\leq K\chi$ was used to make $R_t>0$;
no positivity of $\ka$ is required here. Since every mixed term in the equation is nonnegative,
$$
 (A_t+\chi)^n\geq A_t^n+\chi^n\geq R_t^n+h_t\chi^n\geq R_t^n .
$$
The trace masses $\int_M A_t\wedge\chi^{n-1}\wedge\tau$ are bounded. Local weak compactness of positive currents gives $A_{t_j}\rightharpoonup\Theta$ after passing to a sequence $t_j\downarrow0$. Writing $A_{t_j}=(1+t_j)\omega_0+\ddbarb u_j$, the compactness argument in Remark \ref{rem:limit-potentials} gives $\Theta=\omega_0+\ddbarb u$ for a global basic potential $u$. Apply Lemma~\ref{lem:transfer} to $H_j=A_{t_j}+\chi$. Because $\mathbf{1}_D\chi=0$, the entire divisorial part of $\Theta+\chi$ belongs to $\Theta$. This proves the proposition.
\end{proof}

\subsection*{A strict cone inequality for the current off the divisor}
Let $T=\Theta-\beta[D]+\beta\ka$. Then
$$
 [T]_B=[\omega_0]_B,\qquad T\geq\beta[D]+\beta\ka,
 \qquad T|_{M\setminus D}=(\Theta+\beta\ka)|_{M\setminus D}.
$$
We record the estimate supplied by the smooth positive summand. Suppose $Q_\ell(A_j,G_j)\leq1$ on every $\ell$-plane, where $A_j>0$ and $0\leq G\leq G_j\leq C\theta$. Given $\tau_0>0$, choose $K$ large enough that
$$
 \sum_{r=1}^{\ell}q_r\binom{\ell}{r}(C/K)^r\leq1,\qquad v=\tau_0/K .
$$
Thus $Q_\ell(K\theta,G_j)\leq1$. Convexity gives the same bound for $(A_j+vK\theta)/(1+v)$. Multiplying this form by $1+v$ multiplies its term of order $r$ by $(1+v)^{-r}$. Monotonicity in the second argument and \eqref{eq:background-error} now give, on every plane,
\begin{equation}\label{eq:buffer}
 Q_\ell(A_j+\tau_0\theta,G+d_0\theta)\leq1-e .
\end{equation}
Indeed before adding $d_0\theta$ the bound is $(1+v)^{-1}$. The lower bound $A_j+\tau_0\theta\geq\tau_0\theta$ makes the error in \eqref{eq:background-error} at most $C'd_0$, with $C'$ independent of $j$. Choose $e=\tfrac12(1-(1+v)^{-1})$ and $d_0>0$ with $C'd_0\leq e$.

In the ambient case use $A_j=A_{t_j}$, $G_j=G=\chi$, $\ell=n-1$, and choose $\tau_0\theta\leq\beta\ka/3$. On a small transverse coordinate ball, smoothness gives a constant matrix $G_*$ with $G\leq G_*\leq G+d_0\theta$. For example, if $\theta\geq bI$ and $\|G(x)-G(x_0)\|\leq d_0 b/2$, take $G_*=G(x_0)+(d_0 b/2)I$. Reserving a fixed positive matrix $\rho I$ from $\beta\ka-\tau_0\theta$ leaves for $A_j+\beta\ka-\rho I$ both a uniform positive lower bound and the strict bound in \eqref{eq:buffer} with $G_*$. To pass these bounds to $T$ off $D$ take any supporting inequality $\operatorname{tr}(BH)\geq k$ of the resulting closed convex matrix set and any test function $\psi\geq0$ supported there. In coordinates, with $dV$ Euclidean volume, weak convergence gives
\[\label{eq:distributional-support}
 \langle\operatorname{tr}(BT),\psi\rangle
 =\lim_j\int\psi\operatorname{tr}\bigl(B(A_j+\beta\ka)\bigr)\,dV
 \geq k\int\psi\,dV
\]
when the reserved matrix is included in the defining set for $H$. Section~\ref{sec:gluing} uses precisely these linear inequalities for $T$.

\section{Regularization and gluing in foliated charts}\label{sec:gluing}

Let $(M,\sF_\xi)$ be a compact connected homologically orientable
transversely K\"ahler manifold of transverse complex dimension $m$, whose one-dimensional leaves are generated by $\xi$. Equipped with an invariant characteristic form $\tau$ and a transverse K\"ahler metric. The metric $g=\tau^2+g^T$ makes $\xi$ a unit Killing field.
Its flow has compact closure $\mathbb T$ in the isometry group. No Sasakian structure is assumed in this section. Let $\alpha$ be a smooth closed real basic $(1,1)$-form, $G$ a smooth semipositive basic $(1,1)$-form, and $\theta$ a transverse K\"ahler form. In this section we fix $1\leq\ell\leq m$. A smooth form $A$ satisfies the strict inequality if $A>0$ and
$$
 \sup_{\dim W=\ell}Q_\ell(A|_W,G|_W)<1
$$
at each point. We compare the local potentials on overlapping transverse coordinate
balls following Chen \cite[Proposition~4.3]{Chen}, and glue
them near the divisor using the regularized maximum as in
Datar--Pingali \cite[Proposition~4.1]{DP}. In the transverse setting we also have to handle the ends of a foliated coordinate chart in the leaf direction.

On a finite cover by foliated coordinate charts, we use the constant
backgrounds $G_*\geq G$ and the local matrix sets described after
\eqref{eq:buffer} in Section~\ref{sec:mass}. In each chart, write
$\mathcal K$ for the set of Hermitian matrices $A$ satisfying
$$
 A-\rho I\geq aI,\qquad
 Q_\ell\bigl((A-\rho I)|_W,G_*|_W\bigr)\leq 1-e
 \quad\text{for every complex $\ell$-plane $W$},
$$
where $I$ is the Euclidean Hermitian form in transverse coordinates
and $a,\rho>0$, $0<e<1$ are independent of the chart. For a basic
potential $u$, write $E_c=\{x\in M:\nu(u,x)\geq c\}$, with the
transverse Lelong number normalized relative to $\log|z|$.

\begin{lem}\label{lem:glue}
Let $T=\alpha+\ddbarb u$ be a positive basic current and $D$ an
effective foliated divisor. Suppose that $T\geq b([D]+\theta)$ for
some $b>0$ and that, off $D$, $T$ satisfies the supporting
inequalities of $\mathcal K$ in the distributional sense of
\eqref{eq:distributional-support}. Then there exists $c>0$, depending only on
$a,\rho,e,b$ and the chosen charts, with the following property:

Let $N\subseteq D$ be closed and invariant, and let $h$ be a smooth
basic function on a saturated neighborhood $U$ of $E_c\cup D$.
If $\alpha+\ddbarb h$ satisfies the strict inequality on
$U\setminus N$, then there is a smooth basic function $v$ on $M$
such that $\alpha+\ddbarb v$ satisfies the strict inequality on
$M\setminus N$ and $v=h+C$ near $D$ for some constant $C$.
\end{lem}

\begin{proof}
\textbf{\emph{Local regularization:}}
Choose a smooth local potential $p_i$ of $\alpha$ in each large box and put $w_i=p_i+u$. Then $w_i$ is plurisubharmonic on the transversal. Write $D^2_{\mathbb C}w=(\partial_j\partial_{\bar k}w)_{j,k}$ for the matrix of its complex Hessian. The closed convex set $\mathcal K$ satisfies $\mathcal K+P\subseteq\mathcal K$ for $P\geq0$. Thus, if $\operatorname{tr}(BA)\geq k$ on $\mathcal K$, applying this inequality to $A+tP$ and letting $t\to\infty$ gives $\operatorname{tr}(BP)\geq0$. In particular $B\geq0$. The coefficients of $T$ are measures and $D$ has transverse Lebesgue measure zero. For every such supporting inequality and every continuous test function $\psi\geq0$ of compact support in the ball,
$$
 \int \psi\,d\bigl(\operatorname{tr}(BT)-k\,dV\bigr)
 =\int_{B_i\setminus D}\psi\,d\bigl(\operatorname{tr}(BT)-k\,dV\bigr)
  +\int_{B_i\cap D}\psi\,d\operatorname{tr}(BT)\geq0.
$$
Here $B_i$ denotes the transverse ball, $dV$ denotes coordinate volume, and the last measure is positive since $T$ and $B$ are positive semidefinite. The supporting inequalities therefore hold throughout the box. Convolution with a nonnegative probability kernel gives smooth matrices in $\mathcal K$ wherever the convolution stays inside it.

Choose two successively smaller boxes $V'_i\Subset V_i$ inside each large box, with the $V'_i$ covering $M$. If $z$ is the transverse coordinate of $x\in V_i$, put
$$
 M_i(x,r)=\max_{|a|\leq r}w_i(z+a),\qquad
 u_{i,r}(x)=\bigl(M_i(\cdot,r)*\varrho_{r/4}\bigr)(z)-p_i(x),
$$
where $\varrho$ is a nonnegative smooth radial probability kernel supported in the unit ball. Compactness permits one upper bound on $r$ for all the $V_i$. We claim that $\alpha+\ddbarb u_{i,r}$ has matrix in $\mathcal K$. Indeed first replace $w_i$ by $w_i*\varrho_\delta$. The translates $v_j(z)=(w_i*\varrho_\delta)(z+a_j)$ have Hessians in $\mathcal K$. For any finite collection of such translates and $s>0$ set
$$
 v_s=s^{-1}\log\sum_j e^{sv_j},\qquad
 t_j=\frac{e^{sv_j}}{\sum_k e^{sv_k}},\qquad
 p=\sum_jt_j\partial v_j.
$$
Direct differentiation gives
$$
 \ii\partial\bar\partial v_s
 =\sum_jt_j\ii\partial\bar\partial v_j
   +s\sum_jt_j\ii(\partial v_j-p)\wedge\overline{(\partial v_j-p)}.
$$
The first term lies in $\mathcal K$ and the second is semipositive. Passing to $s\to\infty$ gives all supporting inequalities for $\max_j v_j$. Take increasingly dense finite sets of translations in $\{|a|\leq r\}$. For fixed $\delta$ the smooth function being translated is uniformly continuous on smaller compact sets, so the finite maxima converge locally uniformly to the full maximum. Finally $w_i*\varrho_\delta\downarrow w_i$ as $\delta\downarrow0$ by the submean inequality. The maxima over $|a|\leq r$ decrease to $M_i(x,r)$, since a sequence of maximizing translations has a convergent subsequence and the approximants decrease. These limits pass in distributions by local $L^1$ convergence of plurisubharmonic functions. A last convolution gives the claim. The ball inclusions for a translation by at most $r/4$ also give
$$
 M_i(x,3r/4)\leq p_i(x)+u_{i,r}(x)\leq M_i(x,5r/4).
$$

\textbf{\emph{Comparison on overlaps:}}
For $0<s<t<R$, the maximum principle on each complex line through the center gives
$$
 M_i(x,t)\leq
 \frac{\log(R/t)}{\log(R/s)}M_i(x,s)
 +\frac{\log(t/s)}{\log(R/s)}M_i(x,R).
$$
Thus $t\mapsto M_i(x,e^t)$ is convex and nondecreasing and its slope at $-\infty$ is $\nu(u,x)$. For fixed $r>0$ the function $M_i(\cdot,r)$ is continuous. Indeed for $|z-z'|\leq d<r$ the maximum at $(z',r)$ lies between the maxima at $(z,r-d)$ and $(z,r+d)$, and a finite convex function is continuous in the interior of its interval.

On the intersections of the closures of the $V_i$ there are uniform bounds on the differentials of the transverse coordinate changes and their inverses. To obtain such bounds, cover each compact intersection by finitely many foliated coordinate boxes in which the coordinate change is a single holomorphic map between transversals. On these same boxes the smooth differences of local potentials have uniformly bounded first derivatives. We can therefore fix $L>2$ and $C_0'>0$ such that, for $x\in V_i\cap V_j$ and all sufficiently small $r$,
\begin{equation}\label{eq:overlap}
 u_{i,r}(x)\leq M_j(x,Lr)-p_j(x)+C_0'r,\qquad
 u_{j,r}(x)\geq M_j(x,r/L)-p_j(x).
\end{equation}
For the first inequality map the ball of radius $5r/4$ in chart $i$ into the ball of radius $Lr$ in chart $j$ and use $w_i-w_j=p_i-p_j$ on corresponding plaques. For the second use $r/L<3r/4$.

Define
$$
 s_j(x,r)=\frac{M_j(x,Lr)-M_j(x,r/L)}{2\log L}.
$$
Convexity gives $s_j(x,r)\downarrow\nu(u,x)$ as $r\downarrow0$. Siu's theorem \cite[Chapter~III]{Demailly} on each transversal shows that $E_c$ is closed and foliated analytic. For a compact set $K\subset M\setminus E_c$ there is an $r_0>0$ such that $s_j(x,r)<3c/2$ for $x\in K\cap\overline V_j$ and $0<r\leq r_0$. Indeed the open sets $\{s_j(\cdot,r)<3c/2\}$ increase and cover this compact set as $r\downarrow0$. Put $r_k=r_0L^{-2k}$. At each step
$$
 M_j(x,r_{k-1}/L)-M_j(x,r_k/L)=2\log L\,s_j(x,r_k)\leq 3c\log L.
$$
Summation and monotonicity between consecutive radii yield a uniform $C_K$ for which
\begin{equation}\label{eq:lowerlog}
 M_j(x,r/L)\geq (3c/2)\log r-C_K,\qquad x\in K\cap\overline V_j .
\end{equation}
There is also a bound in the opposite direction at any point with $s_j(x,r)>4c$. For a fixed allowable $R>Lr$, convexity gives
$$
 \frac{M_j(x,R)-M_j(x,Lr)}{\log(R/(Lr))}\geq s_j(x,r)>4c.
$$
The upper bounds on $M_j(\cdot,R)$ are uniform, so
\begin{equation}\label{eq:upperlog}
 M_j(x,Lr)\leq 4c\log r+C_R\qquad\text{if }s_j(x,r)>4c .
\end{equation}

\textbf{\emph{Choice of the functions to be glued.}}
Write $g$ for the invariant bundle-like metric, $H$ for the orthogonal complement of the flow direction, and $D_H F=\frac{\ii}{2}(\d_H\dbar_H-\dbar_H\d_H)F$ for the Hermitian form with matrix $(\nabla^g dF)(Z_j,\overline Z_k)$ in a horizontal complex frame. We identify a Hermitian matrix with its real $(1,1)$-form using the factor $\ii$. On a basic function $F$, the vertical component of $\nabla^g_{Z_j}\overline Z_k$ annihilates $F$, so $D_H F=\ddbarb F$ by the transverse K\"ahler connection. This definition also applies to the smooth, possibly leaf-dependent cutoffs below.

Choose smooth functions $0\leq\zeta_i\leq1$ on $V_i$, zero on $V'_i$ and equal to one near the whole boundary of $V_i$, including the ends in the leaf direction. For a sufficiently small $h_0>0$, set $b_i=-4h_0\zeta_i$. In the coordinate basis
$$
 -\rho I\leq D_H b_i\leq\rho I.
$$
The reserved term $\rho I$ in $\mathcal K$ ensures that $\alpha+D_H(u_{i,r}+b_i)$ satisfies the strict inequality throughout $V_i$. Choose $c>0$ so small that
$$
 8c\log L<h_0,\qquad 4c<b/\pi .
$$
To see the use of the second inequality, write $g_D$ for a local defining function of $D$. By our Poincaré--Lelong convention, $w_i-(b/2\pi)\log|g_D|^2$ is plurisubharmonic. Hence on $D$,
$$
 s_i(x,r)\geq\nu(u,x)\geq (b/\pi)\operatorname{ord}_x(g_D)\geq b/\pi>4c .
$$
All choices of $c$ have been made independently of $U$ and $h$.

If $U=M$, take $v=h$. Otherwise choose invariant neighborhoods $E_c\cup D\subset U_0\Subset U_1\Subset U$. Such neighborhoods exist since the closed saturated sets in question are invariant under $\mathbb T$. Use the functions
$$
 F_i=u_{i,r}+b_i\quad\text{on }V_i,\qquad
 F_*=h+2c\log r\quad\text{on }U_1.
$$
They are compared for one fixed $r>0$ taken sufficiently small. On a compact collar of $\partial U_1$ disjoint from $\overline{U_0}$ choose $j$ such that $x\in V'_j$. Formula \eqref{eq:lowerlog} gives
$$
 F_j-F_*\geq-\tfrac12 c\log r-C>2h_0 .
$$
Near $\partial V_i$ choose the same kind of $j$. There $b_i=-4h_0$ and $b_j=0$. If $s_j(x,r)\leq4c$, formula \eqref{eq:overlap} gives
$$
 F_i-F_j\leq 8c\log L+C_0'r-4h_0<-2h_0 .
$$
If $s_j(x,r)>4c$, the uniform bound on $M\setminus U_0$ implies $x\in U_0$. By \eqref{eq:overlap} and \eqref{eq:upperlog},
$$
 F_i-F_*\leq2c\log r+C<-2h_0 .
$$
The same last inequality holds for every $i$ at $x\in D$, using $j=i$ and $s_i(x,r)>4c$. These bounds also hold on the closures where a chart candidate is defined, because the convolutions use the larger boxes. Compactness now gives a neighborhood of $D$ on which every chart candidate lies below $F_*-h_0$.

\textbf{\emph{The regularized maximum and averaging:}}
Choose an even, nonnegative function
$\lambda\in C^\infty_c((-h_0/4,h_0/4))$ with $\int_{\mathbb R}\lambda=1$.
For $q\geq1$, define the regularized maximum by
$$
 R_q(t_1,\ldots,t_q)
 =\int_{\mathbb R^q}\max_{1\leq a\leq q}(t_a+y_a)
   \prod_{a=1}^q\lambda(y_a)\,dy_1\cdots dy_q .
$$
This is the convolution of the maximum with a smooth probability
kernel. Thus $R_q$ is smooth, convex and nondecreasing in each
argument \cite[Chapter~I, Lemma~5.18]{Demailly}.

The property we use for gluing is the following. If
$t_a\leq t_b-h_0$ for some $b\ne a$, then throughout the support
of the kernel,
$$
 t_a+y_a\leq t_b+y_b-h_0/2.
$$
Hence $t_a+y_a$ never contributes to the maximum. Integrating out
$y_a$ gives exactly $R_{q-1}$ applied to the remaining arguments.
Moreover, $R_1(t)=t$, since $\lambda$ is even.

At each $x\in M$, apply the regularized maximum to the functions
$F_i$ defined at $x$, including $F_*$ whenever $x\in U_1$, and
denote its value by $F(x)$. Near the boundary of each domain, the
preceding comparisons place its function at least $h_0$ below a
function defined across that boundary. We may therefore omit the
former on the inside as well. This gives the same smooth expression
for $F$ on both sides of the boundary. Near $D$, every $F_i$ lies
at least $h_0$ below $F_*$, so $F=R_1(F_*)=F_*$ there.

To check the cone inequality, write $R_a$ and $R_{ab}$ for the
first and second derivatives of $R_q$, evaluated at the local
functions. Monotonicity gives $R_a\geq0$, and differentiating
$R_q(t+s\mathbf 1)=R_q(t)+s$ in $s$ gives $\sum_a R_a=1$.
The horizontal chain rule yields
$$
 \alpha+D_HF
 =\sum_a R_a(\alpha+D_HF_a)
  +\ii\sum_{a,b}R_{ab}\,
       \partial_H F_a\wedge\overline{\partial_H F_b},
$$
where the indices include $*$ whenever $F_*$ occurs. The first
term is a convex combination, and the second is semipositive
because $(R_{ab})\geq0$. Thus $\alpha+D_HF$ satisfies the strict
cone inequality on $M\setminus N$ by convexity and monotonicity.

The cutoffs in $F_i=u_{i,r}-4h_0\zeta_i$ vary along the leaf
direction, so $F$ need not be basic. Let $d\vartheta$ be the
probability Haar measure on $\mathbb T$ and set
$$
 v=\int_{\mathbb T}t^*F\,d\vartheta(t).
$$
Then $v$ is smooth and $\mathbb T$-invariant, hence basic and by the invariance of $\alpha$, we obtain
$$
 \alpha+\ddbarb v
 =\int_{\mathbb T}t^*(\alpha+D_HF)\,d\vartheta(t).
$$
Fix $x\in M\setminus N$. Since $N$ is invariant, the orbit of $x$ lies in $M\setminus N$. The forms $t^* (\alpha+D_HF)_x$ are therefore positive and, since $G$ is invariant, satisfy the cone inequality with the same background $G_x$. By compactness of $\mathbb T$ and of the Grassmannian of $\ell$-planes at $x$, there is a $\delta_x>0$ such that all their $\ell$-plane tests are at most $1-\delta_x$. Their average is positive and satisfies the same bound by convexity of $Q_\ell$. This proves the strict inequality for $\alpha+\ddbarb v$ on $M\setminus N$.

Finally, $D$ is compact and invariant, and the torus acts by
isometries. Hence a sufficiently small metric neighborhood of $D$ is invariant and lies where $F=h+2c\log r$. On this neighborhood, $h$ is basic and therefore invariant under the flow and its closure $\mathbb T$. Averaging gives $v=h+2c\log r$ there, as required.
\end{proof}

\section{The cone condition on foliated subvarieties}\label{sec:ind-resolution}

Let $Z\subset S$ be an irreducible foliated subvariety of transverse
complex dimension $1\leq m<n$, and let $Y\subsetneq Z$ be a closed
foliated analytic subset containing $Z_{\rm sing}$. Choose an
equivariant resolution $\pi:\widetilde S\to S$ of the pair $(Z,Y)$,
and let $\widetilde Z$ be the smooth strict transform of $Z$. Our aim
is to construct on $\widetilde Z$ a positive basic current in the
pullback class $[\pi^*\omega_0|_{\widetilde Z}]_B$ that satisfies
the hypotheses of Lemma~\ref{lem:glue}.

The induced foliation on $\widetilde Z$ is transversely K\"ahler and
homologically orientable, with characteristic form
$\tau=\hat\eta|_{\widetilde Z}$. Let $\ka$ and $D$ be the transverse
K\"ahler form on $\widetilde S$ and the foliated divisor on
$\widetilde Z$ given by Lemma~\ref{lem:ind-positive-divisor}.

\medskip\noindent\textit{The cone condition after pullback.}
Put
$$
 \alpha_0=(\pi^*\omega_0)|_{\widetilde Z},\qquad
 \chi_0=(\pi^*\chi)|_{\widetilde Z}.
$$
These forms may degenerate over $Y$. Lemma~\ref{lem:ind-perturbed}
shows how to perturb the pullback of an ambient strict cone
representative and the background $\chi_0$ so that both are positive
and the cone inequality holds with the original coefficients $q_r$.
We then solve the auxiliary equation~\eqref{eq:ind-forced} by
Theorem~\ref{thm:pde}. Lemma~\ref{lem:transfer} gives the divisorial
lower bound $\Theta\geq\gamma[D]$, for some $\gamma>0$, for a weak
limit $\Theta$ of the solutions. From $\Theta$ we construct the
current required by Lemma~\ref{lem:glue}.

\begin{lem}\label{lem:ind-perturbed}
Suppose $\widehat\Omega_t\in(1+t)[\omega_0]_B$ is a smooth ambient strict cone representative for $t\downarrow0$. There are $s_t>0$ and $L_t>0$ with $s_t\to0$ and $L_ts_t\to0$ such that on $\widetilde Z$
$$
 W_t=\pi^*\widehat\Omega_t+L_ts_t\ka>0,\qquad
 B_t=\chi_0+s_t\ka>0,\qquad Q_m(W_t,B_t)<1 .
$$
\end{lem}
\begin{proof}
Write $\lambda_1(x)\geq\cdots\geq\lambda_n(x)>0$ for the eigenvalues of $\chi$ with respect to $\widehat\Omega_t$ at $x$. For each fixed $t$ take
$$
 L_t=\max\{1,(\min_S\lambda_n)^{-1}\},\qquad s_t=\frac{t}{1+L_t}.
$$
Thus $s_t\leq t$ and $L_ts_t\leq t$. At $y\in\widetilde Z$ consider the injection between transverse Hermitian spaces
$$
 \iota:T^{1,0}_y\widetilde Z\longrightarrow
     T^{1,0}_{\pi(y)}S\oplus T^{1,0}_y\widetilde Z,\qquad
 v\longmapsto(d\pi(v),\sqrt{s_t}\,v),
$$
where the tangent spaces in this formula are taken modulo the flow. The pullbacks of $H=\widehat\Omega_t\oplus L_t\ka$ and $G=\chi\oplus\ka$ are $W_t$ and $B_t$. The ordered eigenvalues of $G$ with respect to $H$ are
$$
 \lambda_1,\ldots,\lambda_n,
 \underbrace{L_t^{-1},\ldots,L_t^{-1}}_{m\text{ times}} .
$$
For $1\leq j\leq m$ the $j$th largest eigenvalue $\mu_j$ on the image of $\iota$ satisfies
$$
 \mu_j=\max_{\substack{V\subset\operatorname{im}\iota\\\dim V=j}}
       \ \min_{0\ne v\in V}\frac{G(v,\bar v)}{H(v,\bar v)}
 \leq \max_{\dim V=j}\ \min_{0\ne v\in V}\frac{G(v,\bar v)}{H(v,\bar v)}
 =\lambda_j .
$$
In particular the estimate applies also to vectors killed by $d\pi$. Since $q_r\geq0$ and $m\leq n-1$, Lemma~\ref{lem:planes} gives
$$
 Q_m(W_t,B_t)
 =\sum_{r=1}^m q_r\sigma_r(\mu_1,\ldots,\mu_m)
 \leq\sum_{r=1}^{n-1}q_r\sigma_r(\lambda_1,\ldots,\lambda_{n-1})<1 .
$$
\end{proof}

\medskip\noindent\textit{The auxiliary equation on the resolution.}

\begin{lem}\label{lem:ind-forcing}
Let $(\widetilde Z,\sF_{\widetilde\xi})$ be the homologically orientable
transversely K\"ahler flow constructed above, equipped with the
invariant characteristic form $\hat\eta|_{\widetilde Z}$.
Assume \eqref{eq:numerical} for $Z$. Let $s$ be the section on
$\widetilde Z$ given by Lemma~\ref{lem:ind-positive-divisor}.
With its metric of curvature $\ka$ set
$$
 R_t=\ka+\delta\,\nddbarb\log(|s|^2+t^2),\qquad 0<\delta<1.
$$
There are $b>0$ independent of $t$ and $a_t>0$ for all small $t$ such that
\begin{equation}\label{eq:ind-forced}
 P_m(A_t,B_t)=bR_t^m+a_tB_t^m,\qquad [A_t]_B=[W_t]_B
\end{equation}
has a smooth positive solution on $\widetilde Z$. It satisfies $Q_m(A_t,B_t)<1$.
\end{lem}
\begin{proof}
For an integrable top-degree basic form $u$ abbreviate $\int_{\widetilde Z}\hat\eta\wedge u$ by $\mathcal I(u)$. By Section~\ref{sec:mass}, $R_t\geq(1-\delta)\ka$ and
$$
 [R_t]_B=[\ka]_B,\qquad R_t\rightharpoonup(1-\delta)\ka+\delta[D].
$$
Writing $p=n-m$, use
$$
 \binom np\binom mr\frac{c_{n-r}}{\binom nr}
     =c_{n-r}\binom{n-r}{p},\qquad 1\leq r\leq m.
$$
It follows from the change of variables to $Z_{\rm reg}$ that $J=\mathcal I(P_m(\alpha_0,\chi_0))$ is precisely the integral in \eqref{eq:numerical} divided by $\binom np$. In particular $J>0$.

Write $\widehat\Omega_t=(1+t)\omega_0+\ddbarb u_t$ and set $U_t=(1+t)\alpha_0+L_ts_t\ka$. Basic Stokes, applied to each wedge product, gives
$$
 \begin{aligned}
 J_t:=\mathcal I(P_m(W_t,B_t))
 &=\mathcal I(U_t^m)
    -\sum_{r=1}^{m}\binom mr q_r\mathcal I\bigl(B_t^r\wedge U_t^{m-r}\bigr)
 \longrightarrow J .
 \end{aligned}
$$
Indeed the displayed expression is polynomial in $1+t,L_ts_t,s_t$ with fixed intersection numbers as coefficients. Choose
$$
 b=\frac{J}{4\mathcal I(\ka^m)},\qquad
 a_t=\frac{J_t-b\mathcal I(\ka^m)}{\mathcal I(B_t^m)} .
$$
The denominator tends to $\mathcal I(\chi_0^m)=\int_{Z_{\rm reg}}\chi^m\wedge\eta>0$. Thus $a_t\to3J/(4\mathcal I(\chi_0^m))>0$. The equality
$$
 \mathcal I(bR_t^m+a_tB_t^m)=b\mathcal I(\ka^m)+a_t\mathcal I(B_t^m)=J_t
$$
is precisely the integral condition for \eqref{eq:ind-forced}.

To apply Theorem~\ref{thm:pde}, put the term containing $B_t^m$ on the right. The equation becomes
$$
 A_t^m=\sum_{r=1}^{m-1}\binom mr q_r B_t^r\wedge A_t^{m-r}+g_tB_t^m,
 \qquad
 g_t=q_m+a_t+b\,\frac{R_t^m}{B_t^m}>0 .
$$
On every $(m-1)$-plane $H$, the condition for a subsolution is $P_{m-1}(W_t|_H,B_t|_H)>0$. Indeed differentiating in $W$ gives
$$
 \left.\frac{d}{du}P_m(W+uV,B_t)\right|_{u=0}
 =m\left(W^{m-1}-\sum_{r=1}^{m-1}\binom{m-1}{r}q_r B_t^r\wedge W^{m-1-r}\right)\wedge V .
$$
The eigenvalue inequality on subspaces and Lemma~\ref{lem:ind-perturbed} give
$$
 Q_{m-1}(W_t|_H,B_t|_H)\leq Q_m(W_t,B_t)<1 .
$$
The construction of $\hat\eta$, the basic Stokes formula and the
positive top intersection on $\widetilde Z$ verify the hypotheses
on the foliated manifold in Theorem~\ref{thm:pde} for
$M=\widetilde Z$ with
$\tau=\hat\eta|_{\widetilde Z}$. The displayed integral identity is its
normalization, $g_t>0$ is its positive basic right-hand side, and
$W_t$ is its strict cone subsolution. The positive-density case of
Theorem~\ref{thm:pde} therefore gives the smooth basic solution on
$\widetilde Z$. When $m=1$ the solution form is explicitly $A_t=(q_1+a_t)B_t+bR_t$. It represents the prescribed class because its integral agrees with that of $W_t$ and top basic cohomology is one-dimensional. Finally \eqref{eq:ind-forced} yields
$$
 1-Q_m(A_t,B_t)=\frac{bR_t^m+a_tB_t^m}{A_t^m}>0,
 \qquad A_t^m\geq bR_t^m .
$$
\end{proof}

We now obtain the current to which the gluing lemma applies. The two bounds needed for weak compactness and mass transfer are
$$
 \mathcal I(A_t\wedge\ka^{m-1})=\mathcal I(U_t\wedge\ka^{m-1})\leq C,\qquad
 \mathcal I(R_t\wedge A_t^{m-1})=\mathcal I(\ka\wedge U_t^{m-1})\leq C .
$$
Here $U_t=(1+t)\alpha_0+L_ts_t\ka$ as above. The classes $[A_t]_B=[U_t]_B$ tend to $[\alpha_0]_B$. Writing $A_t=U_t+\ddbarb u_t$, we have $U_t\to\alpha_0$ smoothly. The compactness argument of Section~\ref{sec:algebra} gives $A_t\rightharpoonup\Theta=\alpha_0+\ddbarb u$ on a subsequence, with $u$ a global basic potential. Apply Lemma~\ref{lem:transfer} on the homologically orientable
transversely K\"ahler flow $(\widetilde Z,\sF_{\widetilde\xi})$,
with $\tau=\hat\eta|_{\widetilde Z}$ and comparison form $\ka$,
using $R_t\geq(1-\delta)\ka$ and $A_t^m\geq bR_t^m$. It gives
$$
 [\Theta]_B=[\alpha_0]_B,\qquad \Theta\geq2\beta[D]\quad\text{for some }\beta>0 .
$$
All these estimates use the fixed positive form $\ka$.

Let $E$ be the divisor on $\widetilde Z$ supported on the exceptional locus and the inverse image of the marked set. Principalization gives such a divisor. It may include strict transforms of marked hypersurfaces. Only $E_{\rm exc}$ was used for relative ampleness. Write $F_E=c_{1,B}(\mathcal O(E),h_E)$ for any smooth basic metric. Such a metric is obtained by torus averaging on the cone and radial extension as above. Choose $C_E\geq0$ with $F_E\leq C_E\ka$ and choose $0<\gamma$ with $\gamma C_E\leq\beta/2$. Then
$$
 \begin{aligned}
 T&=\Theta-\beta[D]+\beta\ka+\gamma([E]-F_E),\qquad [T]_B=[\alpha_0]_B,\\
 T-\beta[D]-\gamma[E]&=(\Theta-2\beta[D])+(\beta\ka-\gamma F_E)
 \geq (\beta/2)\ka .
 \end{aligned}
$$
For $E=0$ take $F_E=0$. In a transverse chart let $d,e$ be equations for $D,E$ including multiplicities and let $u$ be a local plurisubharmonic potential of $T$ with $\ddbarb u=T$. Poincaré--Lelong gives
$$
 \ddbarb\left(u-\frac{\beta}{2\pi}\log|d|^2
                 -\frac{\gamma}{2\pi}\log|e|^2\right)\geq0 .
$$
The expression in parentheses is bounded above on smaller charts. In particular $u$ has the logarithmic upper bounds along both divisors required in Lemma~\ref{lem:glue}.

For the cone inequality, $0\leq\chi_0\leq B_t\leq C\ka$ and $Q_m(A_t,B_t)<1$. Apply \eqref{eq:buffer} with $\theta=\ka$, $G=\chi_0$, and $\tau_0=\beta/4$. There are $d_0,e_0>0$ independent of $t$ with
$$
 Q_m(A_t+\tfrac{\beta}{4}\ka,\chi_0+d_0\ka)\leq1-e_0 .
$$
On $\widetilde Z\setminus(D\cup E)$ we have $A_t+\beta\ka-\gamma F_E\rightharpoonup T$. Even after subtracting $(\beta/4)\ka$ its first argument dominates $A_t+(\beta/4)\ka$. The fixed convex matrix inequalities therefore pass to the distributional limit there as in Section~\ref{sec:mass}. This supplies all the constants required by Lemma~\ref{lem:glue} on balls disjoint from $D\cup E$.

\medskip\noindent\textit{Extension from a smooth foliated submanifold.}

Let $V$ be a compact smooth foliated analytic submanifold of transverse dimension $j<n$. Suppose $v$ is a smooth basic function on $V$ such that $A=\omega_0|_V+\ddbarb v>0$ and $Q_j(A,\chi|_V)<1$. We shall extend $v$ from $V$ to a smooth basic function $\widetilde v$ on a saturated neighborhood $U$ of $V$ in $S$ so that $\omega_0+\ddbarb\widetilde v$ is transverse K\"ahler and satisfies
the strict ambient cone inequality~\eqref{eq:cone} on $U$. In the invariant metric $\eta^2+g^T_\chi$, let $p$ be the nearest-point projection onto $V$ and $\rho=d_V^2$ on a small tube. Both are equivariant for the closure of the Reeb flow, and $v\circ p$ and $\rho$ are basic. At $x\in V$ we have $d\rho(x)=0$ and
$$
 \operatorname{Hess}_x\rho(u,u)=2|u^\perp|^2 .
$$
The transverse normal space is complex, so $\ddbarb\rho$ vanishes on the tangent space and is positive definite on the normal space. In a $\chi$-unitary splitting into tangent and normal spaces the matrix of $\omega_0+\ddbarb(v\circ p+C\rho)$ on $V$ has the form
$$
 M_C=\begin{pmatrix}A&K\\K^*&H+CN\end{pmatrix},\qquad N>0 .
$$
On $V$ compact there are uniform $\nu,a>0$ with $N\geq\nu I$, $A\geq aI$. Thus $D_C=H+CN>0$ for large $C$, $\|D_C^{-1}\|=O(C^{-1})$, and its Schur complement $S_C=A-KD_C^{-1}K^*$ tends uniformly to $A$. In particular $M_C>0$ for large $C$, and
$$
 M_C^{-1}=
 \begin{pmatrix}
 S_C^{-1}&-S_C^{-1}KD_C^{-1}\\
 -D_C^{-1}K^*S_C^{-1}&D_C^{-1}+D_C^{-1}K^*S_C^{-1}KD_C^{-1}
 \end{pmatrix}
 \longrightarrow
 \begin{pmatrix}A^{-1}&0\\0&0\end{pmatrix}.
$$
The largest value of the ambient hyperplane polynomial is obtained on the $n-1$ largest eigenvalues of $M_C^{-1}$. Its limit is $Q_j(A,\chi|_V)$, since $j\leq n-1$ and all the extra eigenvalues tend to zero. Compactness gives $\sup_V Q_j(A,\chi|_V)<1$. For one sufficiently large $C$ the ambient cone inequality therefore holds on $V$ and, by continuity, on a smaller tube. For $j=0$ one uses $C\rho$ alone, and $M_C^{-1}\to0$. The same estimates hold on a compact subset of a smooth stratum when the tubular extension is defined on a neighborhood of that subset.

\section{Proof of the numerical criterion}\label{sec:closing}
We first use induction on transverse dimension to construct strict
subsolutions near proper closed foliated analytic subsets
(Proposition~\ref{prop:neighborhood}). We then apply
Lemma~\ref{lem:glue} at the limiting class of the family
$(1+s)[\omega_0]_B$ to show that the strict cone condition persists
down to $s=0$, completing the proof of Theorem~\ref{thm:main}.

\begin{prop}\label{prop:neighborhood}
Assume \eqref{eq:numerical}. Suppose $(1+t)[\omega_0]_B$ has a smooth strict cone representative for every sufficiently small $t>0$. Every proper closed foliated analytic subset $Z$ has a saturated neighborhood on which a smooth basic potential $h_Z$ makes $\omega_0+\ddbarb h_Z$ transverse K\"ahler and strictly satisfies \eqref{eq:cone}.
\end{prop}

\begin{proof}
We argue by induction on the transverse dimension $m$ of $Z$. Write
$\mathbb T$ for the closure of the Reeb flow and, for $f\in C^\infty(S)$,
denote its average with respect to Haar probability measure by
$$
 \bar f(x)=\int_{\mathbb T}f(t\cdot x)\,d\vartheta(t).
$$
Then $\bar f$ is smooth and basic. All distances below are taken with
respect to the metric $\eta^2+g^T_\chi$.

If $m=0$, then $Z$ is a finite union of closed leaves. On disjoint
tubes about these leaves, multiply the squared distance to each leaf
by a smooth cutoff equal to one near the leaf. Extend by zero, sum,
and denote the resulting function by $\rho$. Along each leaf the
transverse Hessian of $\bar\rho$ is positive definite, since the
torus acts by isometries and preserves the leaf. Thus
$\omega_0+C\ddbarb\bar\rho$ satisfies \eqref{eq:cone} along $Z$ for
$C$ sufficiently large, by Lemma~\ref{lem:planes}. Its strictness
locus is the required saturated neighborhood.

Suppose $m>0$. Let $Z_1,\ldots,Z_q$ be the irreducible components of
transverse dimension $m$, and put
$$
 Y_0=Z_{<m}\cup\bigcup_i (Z_i)_{\rm sing}
          \cup\bigcup_{i<j}(Z_i\cap Z_j),
$$
where $Z_{<m}$ is the union of the remaining components. Thus
$\dim^T Y_0<m$, and $Z\setminus Y_0$ is smooth. Resolve each pair
$(Z_i,Z_i\cap Y_0)$ and write $\pi_i:\widetilde Z_i\to Z_i$ for
the resulting map and $E_i$ for the divisor over $Z_i\cap Y_0$.
Lemma~\ref{lem:ind-positive-divisor} gives a divisor $D_i$ on
$\widetilde Z_i$. The construction following
Lemma~\ref{lem:ind-forcing}, using Lemma~\ref{lem:transfer} and
\eqref{eq:buffer}, gives a current $T_i\in[\pi_i^*\omega_0]_B$
satisfying the current hypotheses of Lemma~\ref{lem:glue} with
divisor $D_i+E_i$.

Let $c_i>0$ be the threshold in Lemma~\ref{lem:glue} for $T_i$, and set
$$
 K_i=D_i\cup E_i\cup\{x:\nu(T_i,x)\geq c_i\},
 \qquad Y=Y_0\cup\bigcup_i\pi_i(K_i),
$$
where divisors in a union denote their supports. By Siu's theorem on
each transversal, $K_i$ is analytic of transverse dimension at most
$m-1$ \cite[Chapter~III, Corollary~8.5]{Demailly}. Its punctured cone
therefore has complex dimension at most $m$. Remmert's proper mapping
theorem, applied to the resolution over an open annulus in the cone,
shows that its image is analytic of dimension at most $m$
\cite[Chapter~II, Theorem~8.8]{Demailly}. Removing the complex
radial--Reeb direction gives $\dim^T\pi_i(K_i)\leq m-1$. The induction
hypothesis now gives a smooth basic function $h$ near $Y$ such that
$A_h=\omega_0+\ddbarb h$ is positive and satisfies \eqref{eq:cone}.

Off $E_i$, the map $\pi_i$ identifies the transverse tangent space
of $\widetilde Z_i$ with an $m$-plane in $S$. Thus, wherever $h$ is
defined, Lemma~\ref{lem:planes} gives
$$
 Q_m(\pi_i^*A_h,\pi_i^*\chi)<1\qquad\text{off }E_i.
$$
Apply Lemma~\ref{lem:glue} with $N=E_i$ and local potential $\pi_i^*h$.
After subtracting a constant, the resulting potential equals
$\pi_i^*h$ near $E_i$ and descends to a smooth basic function $w_i$
on $Z_i\setminus Y_0$ satisfying
$$
 A_i=\omega_0|_{Z_i}+\ddbarb w_i>0,\qquad
 Q_m(A_i,\chi|_{Z_i})<1.
$$
By properness of $\pi_i$, $w_i=h|_{Z_i}$ near $Z_i\cap Y_0$.
Consequently the $w_i$, together with $h|_{Y_0}$, define a function
$w$ on $Z$ which agrees with $h|_Z$ near $Y_0$.

We now extend $w$ to $S$. Use $h$ near $Y_0$ and extend $w$ locally
from the smooth submanifold $V=Z\setminus Y_0$ by tubular projection.
An ordinary smooth partition of unity gives $F\in C^\infty(S)$
with $F|_Z=w$ and $F=h$ near $Y_0$. Put $H=\bar F$. Since $w$ is
basic and continuous on $Z$, it is constant on the closure of each
Reeb orbit, so $H|_Z=w$. Moreover, $H$ and $h$ have the same derivatives
through order two on $Y_0$: for $x\in Y_0$ and $t\in\mathbb T$, the
point $t\cdot x$ lies in $Y_0$, where $F$ agrees locally with $h$,
and $t^*h=h$. Hence $A_H=\omega_0+\ddbarb H$ is already positive
and satisfies \eqref{eq:cone} on $Y_0$.

Let $K$ be the set of points of $Z$ where $A_H$ fails positivity
or \eqref{eq:cone}. Then $K$ is a compact subset of $V$. If $K$ is
empty, take $h_Z=H$. Otherwise, on a tube about $V$ in
$S\setminus Y_0$, let $r^2$ be the squared normal distance to $V$.
Choose an ordinary smooth cutoff $\zeta\geq0$ compactly supported in
this tube and equal to one near $K$. Extend $\rho=\zeta r^2$ by zero
to $S$. Since $r^2=0$ and $d r^2=0$ on $V$, averaging gives
$$
 \operatorname{Hess}_x\bar\rho(u,u)
    =2\bar\zeta(x)|u^\perp|^2,\qquad x\in V.
$$
Here $u^\perp$ is the normal component to $V$. The identity follows
because $\mathbb T$ preserves $V$ and the metric. In particular
$\ddbarb\bar\rho$ is semipositive along $Z$, vanishes on $Y_0$, and
is positive in the transverse normal directions on $K$.

Set $h_Z=H+C\bar\rho$. At $x\in K$, the tangential block of $A_H$
is $A_i$, since $H|_{Z_i\setminus Y_0}=w_i$. In a $\chi$-unitary
tangent--normal splitting the matrix of $\omega_0+\ddbarb h_Z$ is
therefore
$$
 M_C=\begin{pmatrix}A_i&B\\ B^*&L+CN\end{pmatrix},
 \qquad N>0.
$$
As $C\to\infty$, $M_C$ is positive and
$M_C^{-1}\to\operatorname{diag}(A_i^{-1},0)$. By
Lemma~\ref{lem:planes}, the largest ambient hyperplane test tends to
$Q_m(A_i,\chi|_{Z_i})<1$. This is the normal extension argument of
\cite[Lemma~5.1]{DP}. Strictness is open and is preserved by increasing
$C$, so compactness gives one $C$ valid on $K$. On $Z\setminus K$,
$A_H$ is already strict and the added form is semipositive. Thus
$\omega_0+\ddbarb h_Z$ is positive and satisfies \eqref{eq:cone}
along all of $Z$. Since this form and $\chi$ are basic, the open set
where both conditions hold is saturated and contains $Z$.
\end{proof}

\begin{proof}[\bf Proof of Theorem~\ref{thm:main}]
A solution satisfying \eqref{eq:cone} is itself a strict representative. Theorem~\ref{thm:pde} constructs the solution from such a representative, and Lemma~\ref{lem:planes} gives the numerical inequalities. It remains to construct the representative assuming \eqref{eq:numerical}. When all $c_k=0$, including the case $n=1$, one can use $\omega_0$. Otherwise set
$$
 I=\{s\geq0:(1+s)[\omega_0]_B
     \text{ has a transverse K\"ahler representative satisfying \eqref{eq:cone}}\}.
$$
For large $s$ use $(1+s)\omega_0$. Indeed the terms in $Q_{n-1}$ scale by $(1+s)^{-r}$, $1\leq r\leq n-1$, so their sum tends uniformly to zero. If $A_s$ is strict, scaling it by $(1+s')/(1+s)$ proves $s'\in I$ for $s'\geq s$. Strictness on the compact hyperplane bundle gives the same conclusion for $s'$ near $s$. Thus $I$ is nonempty, relatively open and upward closed.

Put $s_*=\inf I$ and $\omega_*=(1+s_*)\omega_0$. Since $(1+t)(1+s_*)-1>s_*$ for $t>0$, the classes $(1+t)[\omega_*]_B$ all have strict cone representatives. To check the other hypotheses at $s_*$, let $V$ have transverse dimension $m$ and set
$$
 A=\int_{V_{\rm reg}}\eta\wedge\omega_0^m,\qquad
 B_r=\binom mr q_r\int_{V_{\rm reg}}\eta\wedge\chi^r\wedge\omega_0^{m-r}\geq0 .
$$
For every $\lambda\geq1$,
$$
 \begin{aligned}
 \int_{V_{\rm reg}}\eta\wedge P_m(\lambda\omega_0,\chi)
 &=\lambda^m A-\sum_{r=1}^m\lambda^{m-r}B_r\\
 &\geq\lambda^{m-1}\left(A-\sum_{r=1}^m B_r\right)
          +(\lambda-1)\lambda^{m-1}A .
 \end{aligned}
$$
At $\lambda=1+s_*$ this is positive for each proper $V$ by hypothesis. For $V=S$ it is nonnegative by \eqref{eq:normal} and the assumption on the mean of $f$.

Choose the foliated divisor $D$ of positive curvature from Lemma~\ref{lem:ind-positive-divisor} for the identity map of $S$. Proposition~\ref{prop:ambient} and Section~\ref{sec:mass} give
$$
 T\in[\omega_*]_B,\qquad T\geq\beta[D]+\beta\ka,
$$
with the local strict inequalities of Lemma~\ref{lem:glue} for $\ell=n-1$. Fix the threshold $c$ of that lemma for this $T$, and take $Z=D\cup\{\nu(T,\cdot)\geq c\}$. This is a proper closed foliated analytic set. Proposition~\ref{prop:neighborhood}, applied with reference $\omega_*$, gives a strict local subsolution near $Z$. Lemma~\ref{lem:glue} with $N=\varnothing$ gives a global smooth basic $v$ for which $\omega_*+\ddbarb v$ is strict. Thus $s_*\in I$. Relative openness would put a smaller nonnegative number in $I$ if $s_*>0$, so $s_*=0$. This proves the implication from the numerical tests and finishes the proof.
\end{proof}


\begin{thebibliography}{TWWY}

\bibitem[Ba23]{Ballal}
A.~Ballal, \emph{The supercritical deformed Hermitian Yang--Mills
equation on compact projective manifolds}, Illinois J. Math.
\textbf{67} (2023), no.~1, 73--99.
\href{https://doi.org/10.1215/00192082-10417484}{doi:10.1215/00192082-10417484}.

\bibitem[BHV]{BHV}
L.~Bedulli, W.~He and L.~Vezzoni, \emph{Second-order geometric flows
on foliated manifolds}, J. Geom. Anal. \textbf{28} (2018), no.~1,
697--725.

\bibitem[Be23]{B20}
R.~J.~Berman, \emph{Conical Calabi--Yau metrics on toric affine
varieties and convex cones}, J. Differential Geom. \textbf{125}
(2023), no.~2, 345--377. MR4649389.

\bibitem[BG08]{BG}
C.~P.~Boyer and K.~Galicki, \emph{Sasakian Geometry}, Oxford
Mathematical Monographs, Oxford University Press, 2008.

\bibitem[Ch21]{Chen}
G.~Chen, \emph{The $J$-equation and the supercritical deformed
Hermitian--Yang--Mills equation}, Invent. Math. \textbf{225}
(2021), 529--602.

\bibitem[Ch00]{XXChen2000}
X.~Chen, \emph{On the lower bound of the Mabuchi energy and its
application}, Internat. Math. Res. Notices (2000), no.~12, 607--623.

\bibitem[CC21]{CCScalar}
X.~Chen and J.~Cheng, \emph{On the constant scalar curvature
K\"ahler metrics (II)---Existence results}, J. Amer. Math. Soc.
\textbf{34} (2021), no.~4, 937--1009.


\bibitem[CS17]{CSToric}
T.~C.~Collins and G.~Sz\'ekelyhidi, \emph{Convergence of the
$J$-flow on toric manifolds}, J. Differential Geom. \textbf{107}
(2017), no.~1, 47--81.

\bibitem[CS18]{CS}
T.~C.~Collins and G.~Sz\'ekelyhidi, \emph{$K$-semistability for
irregular Sasakian manifolds}, J. Differential Geom. \textbf{109}
(2018), no.~1, 81--109.


\bibitem[DP21]{DP}
V.~V.~Datar and V.~P.~Pingali, \emph{A numerical criterion for
generalised Monge--Amp\`ere equations on projective manifolds},
Geom. Funct. Anal. \textbf{31} (2021), no.~4, 767--814.
\href{https://doi.org/10.1007/s00039-021-00577-1}{doi:10.1007/s00039-021-00577-1}.

\bibitem[De12]{Demailly}
J.-P.~Demailly, \emph{Complex Analytic and Differential Geometry},
online book, version of June 21, 2012, Chapter~III,
\emph{Positive Currents and Lelong Numbers}.

\bibitem[DP04]{DemPaun}
J.-P.~Demailly and M.~P\u{a}un, \emph{Numerical characterization
of the K\"ahler cone of a compact K\"ahler manifold},
Ann. of Math. (2) \textbf{159} (2004), 1247--1274.

\bibitem[DS17]{DS}
S.~Donaldson and S.~Sun, \emph{Gromov--Hausdorff limits of K\"ahler
manifolds and algebraic geometry, II}, J. Differential Geom.
\textbf{107} (2017), no.~2, 327--371.

\bibitem[El90]{EK}
A.~El Kacimi-Alaoui, \emph{Op\'erateurs transversalement elliptiques
sur un feuilletage riemannien et applications}, Compositio Math.
\textbf{73} (1990), 57--106.

\bibitem[FLM]{FLM}
H.~Fang, M.~Lai and X.~Ma, \emph{On a class of fully nonlinear
flows in K\"ahler geometry}, J. Reine Angew. Math.
\textbf{653} (2011), 189--220.

\bibitem[FLSW]{FLSW}
H.~Fang, M.~Lai, J.~Song and B.~Weinkove, \emph{The $J$-flow
on K\"ahler surfaces: a boundary case}, Anal. PDE \textbf{7}
(2014), no.~1, 215--226.

\bibitem[Fa19]{Faulk}
M.~Faulk, \emph{On Yau's theorem for effective orbifolds},
Expo. Math. \textbf{37} (2019), no.~4, 382--409.

\bibitem[FZ19]{FZ}
K.~Feng and T.~Zheng, \emph{Transverse fully nonlinear equations
on Sasakian manifolds and applications}, Adv. Math. \textbf{357}
(2019), 106830.

\bibitem[GMSW]{GMSW}
J.~P.~Gauntlett, D.~Martelli, J.~Sparks and D.~Waldram,
\emph{Sasaki--Einstein metrics on $S^2\times S^3$},
Adv. Theor. Math. Phys. \textbf{8} (2004), 711--734.

\bibitem[GT01]{GT}
D.~Gilbarg and N.~S.~Trudinger, \emph{Elliptic Partial Differential
Equations of Second Order}, Classics in Mathematics, Springer-Verlag,
Berlin, 2001.

\bibitem[GL10]{GuanLi}
B.~Guan and Q.~Li, \emph{Complex Monge--Amp\`ere equations and
totally real submanifolds}, Adv. Math. \textbf{225} (2010), 1185--1223.

\bibitem[He18]{HeScalar}
W. He and J. Li, \emph{Geometric pluripotential theory on Sasaki manifolds}, J. Geom. Anal. {\bf 31} (2021), no.~2, 1093--1179; MR4215260


\bibitem[Ko87]{Kob}
S.~Kobayashi, \emph{Differential Geometry of Complex Vector Bundles},
Publications of the Mathematical Society of Japan, vol.~15,
Princeton University Press, 1987.

\bibitem[Ko07]{Kollar}
J.~Koll\'ar, \emph{Lectures on Resolution of Singularities},
Annals of Mathematics Studies, vol.~166, Princeton University Press,
2007.

\bibitem[LS15]{LS}
M.~Lejmi and G.~Sz\'ekelyhidi, \emph{The $J$-flow and stability},
Adv. Math. \textbf{274} (2015), 404--431.


\bibitem[MS06]{MS}
D. Martelli and J. Sparks, \emph{Toric geometry, Sasaki-Einstein manifolds and a new infinite class of AdS/CFT duals}, Comm. Math. Phys. {\bf 262} (2006), no.~1, 51--89; MR2200882


\bibitem[Ma92]{Masa}
X.~Masa, \emph{Duality and minimality in Riemannian foliations},
Comment. Math. Helv. \textbf{67} (1992), 17--27.

\bibitem[Mo88]{Mol}
P.~Molino, \emph{Riemannian Foliations}, Progress in Mathematics,
vol.~73, Birkh\"auser, 1988.

\bibitem[Ru79]{Rummler}
H.~Rummler, \emph{Quelques notions simples en g\'eom\'etrie
riemannienne et leurs applications aux feuilletages compacts},
Comment. Math. Helv. \textbf{54} (1979), 224--239.

\bibitem[Si24]{SivaramHessian}
P.~Sivaram, \emph{A note on the PDE approach to the $L^\infty$
estimates for complex Hessian equations on transverse K\"ahler
manifolds}, Bull. Lond. Math. Soc. \textbf{56} (2024), no.~11,
3542--3564.

\bibitem[Si26]{Sasaki}
P.~Sivaram, \emph{Numerical Characterization of the Transverse
K\"ahler Cone of a Sasaki Manifold}, manuscript in preparation, 2026.

\bibitem[SWZ]{SWZ}
K.~Smoczyk, G.~Wang and Y.~Zhang, \emph{The Sasaki--Ricci flow},
Internat. J. Math. \textbf{21} (2010), 951--969.

\bibitem[So20]{Song}
J.~Song, \emph{Nakai--Moishezon criterions for complex Hessian
equations}, preprint (2020).
\href{https://arxiv.org/abs/2012.07956}{arXiv:2012.07956}.

\bibitem[SW08]{SW}
J.~Song and B.~Weinkove, \emph{On the convergence and singularities
of the $J$-flow with applications to the Mabuchi energy},
Comm. Pure Appl. Math. \textbf{61} (2008), 210--229.

\bibitem[SW12]{SWdeg}
J.~Song and B.~Weinkove, \emph{The degenerate $J$-flow and the
Mabuchi energy on minimal surfaces of general type},
Univ. Iagel. Acta Math. (2012), no.~50, 89--106.

\bibitem[Sz18]{Szekelyhidi}
G.~Sz\'ekelyhidi, \emph{Fully non-linear elliptic equations on
compact Hermitian manifolds}, J. Differential Geom. \textbf{109}
(2018), no.~2, 337--378.

\bibitem[Ti87]{Tian}
G.~Tian, \emph{On K\"ahler--Einstein metrics on certain K\"ahler
manifolds with $C_1(M)>0$}, Invent. Math. \textbf{89} (1987),
225--246.

\bibitem[TWWY]{TWWY}
V.~Tosatti, Y.~Wang, B.~Weinkove and X.~Yang,
\emph{$C^{2,\alpha}$ estimates for nonlinear elliptic equations in
complex and almost complex geometry}, Calc. Var. Partial Differential
Equations \textbf{54} (2015), 431--453.

\bibitem[VZ16]{VZ}
L.~Vezzoni and M.~Zedda, \emph{On the $J$-flow in Sasakian
manifolds}, Ann. Mat. Pura Appl. (4) \textbf{195} (2016),
no.~3, 757--774.

\bibitem[We04]{Weinkove04}
B.~Weinkove, \emph{Convergence of the $J$-flow on K\"ahler
surfaces}, Comm. Anal. Geom. \textbf{12} (2004), no.~4, 949--965.

\bibitem[Ze16]{Zedda}
M.~Zedda, \emph{On the convergence of the Sasaki $J$-flow},
Ann. Global Anal. Geom. \textbf{49} (2016), no.~4, 393--407.

\bibitem[ZZ21]{ZZ}
Y.~Zhang and T.~Zheng, \emph{Positivity in foliated manifolds and
geometric applications}, preprint (2021), revised 2023.
\href{https://arxiv.org/abs/2109.03996}{arXiv:2109.03996}.

\end{thebibliography}
\end{document}